\documentclass[12pt, reqno]{amsart}

\usepackage{fullpage}
\usepackage{amsmath}
\usepackage{amssymb}
\usepackage{amsthm}
\usepackage{graphicx}
\usepackage{placeins}
\usepackage{extpfeil}
\usepackage{enumerate}
\usepackage{caption}
\usepackage{subcaption}
\usepackage{hyperref}
\usepackage{xcolor}
\usepackage{pbox}
\usepackage[numbers,sort&compress]{natbib}
\usepackage{comment}
\usepackage{multirow}

\newtheorem{thm}{Theorem}[section]
\newtheorem{prop}{Proposition}[section]

\newtheorem{rmk}{Remark}[section]
\newtheorem{lem}{Lemma}[section]

\newtheorem{cor}{Corollary}[section]

\newcommand{\be}{\begin{equation}} 
\newcommand{\ee}{\end{equation}}
\newcommand{\bee}{\begin{equation*}}
\newcommand{\eee}{\end{equation*}}

\DeclareMathOperator*{\supp}{supp}

\newcommand*{\avint}{\mathop{\ooalign{$\int$\cr$-$}}}

\newcommand{\R}{\mathbb{R}}
\newcommand{\Z}{\mathbb{Z}}
\newcommand{\bS}{\mathbb{S}}

\newcommand{\bmx}{\begin{bmatrix}}
\newcommand{\emx}{\end{bmatrix}}

\newif\ifshow

\NewDocumentEnvironment{details}{+b}
{%
  \ifshow
    \textit{\textbf{Details:}}
    #1
    \rightline{\textit{\textbf{/Details}}}
  \fi
}
{}

\title[Caffarelli-Kohn-Nirenberg inequalities in Besov spaces]{Caffarelli-Kohn-Nirenberg inequality in Besov spaces}
\author[Kazuo Yamazaki]{Kazuo Yamazaki}  
\address{University of Nebraska, Lincoln, Department of Mathematics, 243 Avery Hall, PO Box 880130, Lincoln, NE 68588-0130, U.S.A.; Phone: 402-473-3731; Fax: 402-472-8466}
\email{kyamazaki2@unl.edu}
\author[Xukai Yan]{Xukai Yan}  
\address{Oklahoma State University, 401 Mathematical Sciences Building, Stillwater, OK 74078, U.S.A.}
\email{xuyan@okstate.edu} 
\date{}

\allowdisplaybreaks
\begin{document}

\begin{abstract}
In 1984, Caffarelli, Kohn, and Nirenberg considered a family of weighted Gagliardo-Nirenberg-Sobolev interpolation inequalities. Nguyen and Squassina extended these inequalities to fractional Sobolev spaces. As an extension of these inequalities, we establish Caffarelli-Kohn-Nirenberg inequalities in Besov spaces on both the full space and on cones.  Under natural assumptions on the parameters, we obtain necessary and sufficient conditions for the inequalities to hold. Moreover, we extend Gagliardo-Nirenberg-Sobolev interpolation inequalities to Besov spaces to include a broader range of parameters. We also extend a nonlinear Poincar\'{e}'s inequality to Besov spaces. These two ingredients play important roles in our proof of the above mentioned Caffarelli-Kohn-Nirenberg inequalities in Besov spaces. 
\end{abstract}

\maketitle 

\section{Introduction}

Let $d\ge 1$ be an integer, and $\tau, p, q, a, \gamma,\alpha, \beta\in\R$. Consider the following conditions. 
\be\label{eqNCB_1}
  \tau>0, \quad p, q\ge 1, \quad 0\le a\le 1,
\ee
 \begin{equation}\label{eqNCB_2}
    \frac{1}{\tau}+\frac{\gamma}{d}>0, \quad \frac{1}{p}+\frac{\alpha}{d}>0, \quad \frac{1}{q}+\frac{\beta}{d}>0, 
    \end{equation}
     \begin{equation}\label{eqNCB_3}
      \frac{1}{\tau}+\frac{\gamma}{d}=a\Big(\frac{1}{p}+\frac{\alpha-1}{d}\Big)+(1-a)\Big(\frac{1}{q}+\frac{\beta}{d}\Big), 
    \end{equation}
     \begin{equation}\label{eqNCB_4}
     \gamma \le a\alpha+(1-a)\beta, 
    \end{equation}
     \begin{equation}\label{eqNCB_5}
     \frac{1}{\tau}\le \frac{a}{p}+\frac{1-a}{q} \quad \textrm{ if } a=0 \textrm{ or } a=1 \textrm{ or }\frac{1}{\tau}+\frac{\gamma}{d}=\frac{1}{p}+\frac{\alpha-1}{d}=\frac{1}{q}+\frac{\beta}{d}. 
    \end{equation}
  In \cite{CKN}, Caffarelli, Kohn, and Nirenberg established the following classical weighted interpolation inequality, commonly known as the Caffarelli-Kohn-Nirenberg (CKN) inequality.  

\medskip

\noindent\textbf{Theorem A. (\cite{CKN})}   \emph{Let  $d\ge 1$, and 
   $\tau, p, q, a, \gamma, \alpha, \beta$ satisfy (\ref{eqNCB_1}) and (\ref{eqNCB_2}). 
        Then there exists a constant $C>0$ such that 
               \begin{equation}\label{eq_CKN}
     \||x|^{\gamma}u\|_{L^{\tau}(\mathbb{R}^d)}\le C\||x|^{\alpha}\nabla u\|_{L^p(\mathbb{R}^d)}^a\||x|^{\beta}u\|_{L^q(\mathbb{R}^d)}^{1-a} 
  \end{equation}
  holds for all $u\in C^1_c(\mathbb{R}^d)$ if and only if  (\ref{eqNCB_3})-(\ref{eqNCB_5}) hold.   
  } 
\medskip

Under the condition (\ref{eqNCB_1}), condition (\ref{eqNCB_2}) holds if and only if the three terms $\||x|^{\gamma}u\|_{L^{\tau}(\mathbb{R}^d)}$, $\||x|^{\alpha}\nabla u\|_{L^p(\mathbb{R}^d)}$ and $\||x|^{\beta}u\|_{L^q(\mathbb{R}^d)}$ are finite for all $u\in C_c^{1}(\mathbb{R}^d)$. 

The best constant and the existence, nonexistence, and symmetry of extremal functions of various cases of (\ref{eq_CKN}) have been  extensively studied, see, e.g. Catrina and Wang \cite{CW},  Dolbeault,  Esteban, and Loss \cite{DEL}, and the references therein. 
Hardy and Hardy-Sobolev inequalities with  cylindrical weights, as well as  their best constants and extremal functions, were extensively studied, see, e.g. \cite{BT, BaoChen, GM2009a, M2008, TT} and the book \cite{Mazya} by  Maz'ya. 
More recently, anisotropic Hardy, Hardy-Sobolev, and CKN-type inequalities involving mixed cylindrical and spherical weights have been studied in \cite{ LY21, LY23, BaoChen, HY25, MN25, CMN26}.
In a different direction, Bahouri, Chemin, and Gallagher \cite{BCG1,BCG2} established refined Hardy inequalities involving homogeneous Besov norms.   
  
  Extensions of the CKN inequalities  to higher-order derivatives and fractional derivatives have also been extensively studied. Lin \cite{Lin} generalized (\ref{eq_CKN})  to include derivatives of  order that is arbitrary nonnegative integer. Nguyen and Squassina \cite{NS18} extended the CKN inequalities to fractional Sobolev spaces and subsequently established related inequalities involving nonlocal functionals \cite{NS2}. 
  The limiting behavior of fractional Sobolev seminorms was studied by 
  Bourgain,  Brezis, and  Mironescu \cite{BBM1, BBM2} and Maz’ya  and  Shaposhnikova  \cite{MS}. Frank and Seiringer \cite{FS} established the sharp fractional Hardy inequality. 
  Duarte and Drumond Silva \cite{DS23} established weighted Gagliardo-Nirenberg-Sobolev inequalities involving fractional derivatives of Riesz and Bessel type.  Maldonado and Soria \cite{MS26} established anisotropic CKN inequalities involving higher-order fractional derivatives. 

\subsection{Motivation and Besov seminorms}
In this paper, we study an extension of the fractional CKN inequalities of Nguyen and Squassina \cite{NS18} to Besov spaces. We first recall the formulation of the fractional CKN inequalities in \cite{NS18}. 
Let
\begin{equation}\label{NS:para}
p \in (1,\infty),\quad  s \in (0,1), \quad  \alpha_{1},\alpha_{2} \in \mathbb{R}, \quad \alpha:=\alpha_1+\alpha_2. 
\end{equation}
Following \cite{NS18}, for a measurable set $\Omega \subset \mathbb{R}^{d}$  and a measurable function $u:\Omega\to\R$,  we define 
\begin{subequations}
\begin{align}
& \lVert u \rVert_{\dot{W}^{s,p}(\Omega)}^{p} := \int_{\Omega}\int_{\Omega} \frac{  \lvert u(x) - u(y) \rvert^{p}}{\lvert x-y \rvert^{d+sp}} dx dy, \label{W:s,p}\\
&\lVert u \rVert_{\dot{W}^{s,p,\alpha}(\Omega)}^{p} := \int_{\Omega}\int_{\Omega} \frac{ \lvert x \rvert^{\alpha_{1} p} \lvert y \rvert^{\alpha_{2} p} \lvert u(x) - u(y) \rvert^{p}}{\lvert x-y \rvert^{d+sp}} dx dy. \label{Weighted:W:s,p}  
\end{align}
\end{subequations}
Here, $\lVert u \rVert_{\dot{W}^{s,p}(\Omega)}$ is the classical Gagliardo seminorm  
and $\lVert u \rVert_{\dot{W}^{s,p, \alpha}(\Omega)}$ is the corresponding weighted seminorm. The weighted seminorm depends on both $\alpha_1, \alpha_2$, which are implicit in the notation.  
Under suitable assumptions on the parameters, \cite[Theorem 1.1]{NS18} established the fractional CKN inequality, namely the existence of a constant $C > 0$ such that 
\begin{equation}\label{NS18:main:result}
\lVert \, \lvert x \rvert^{\gamma} u \rVert_{L^{\tau}(\mathbb{R}^{d})} \leq C \lVert u \rVert_{\dot{W}^{s,p,\alpha} (\mathbb{R}^{d})}^{a} \lVert \, \lvert x \rvert^{\beta} u \rVert_{L^{q}(\mathbb{R}^{d})}^{1-a} 
\end{equation}
for all $u\in C_c^1(\mathbb R^d)$ if $\frac{1}{\tau}+\frac{\gamma}{d}>0$, and for all $u\in C_c^1(\mathbb R^d\setminus\{0\})$ if $\frac{1}{\tau}+\frac{\gamma}{d}<0$. In the critical case $\frac{1}{\tau}+\frac{\gamma}{d}=0$, they also established analogous inequalities with logarithmic corrections on the left-hand side  (see \cite[Theorem 3.1 and Remark 3.3]{NS18}). 
To explain our motivation, we now recall the classical Littlewood-Paley characterization of Besov spaces on $\mathbb{R}^{d}$ and various extensions to bounded domains. 
 Let $\chi$ and $\rho$ be nonnegative radial functions in $C^{\infty}_c(\mathbb{R}^{d})$, where the support of $\chi$ is contained in a ball while the support of $\rho$ is in an annulus, such that 
\begin{equation*}
\begin{split}
& \chi(\xi) + \sum_{j\geq 0} \rho(2^{-j} \xi) = 1, \quad \forall \, \xi \, \in \mathbb{R}^{d}, \\
& 
\supp (\chi) \cap \supp (\rho(2^{-j} \cdot)) = \emptyset, \quad \forall \, j \in \mathbb{N}, \\
&  \supp (\rho(2^{-i} \cdot)) \cap \supp (\rho(2^{-j} \cdot)) = \emptyset,  \quad \forall \,  i, j\in\Z \text{ such that } \lvert i-j \rvert > 1. 
\end{split}
\end{equation*}
Here we denote $\mathbb{N} := \{1, 2, \hdots, \}$. Set $\rho_{j}(\cdot) := \rho(2^{-j} \cdot)$ for $j\in\Z$. Let $\mathcal S'(\mathbb R^d)$ denote the space of tempered distributions on $\mathbb R^d$. For $f\in\mathcal S'(\mathbb R^d)$, define the inhomogeneous Littlewood-Paley operators for $j \in \mathbb{N} \cup \{0, -1\}$ by 
\begin{equation*}
\Delta_{j} f := 
\begin{cases}
\mathcal{F}^{-1} (\chi) \ast f, & \text{ if } j = -1, \\
\mathcal{F}^{-1} (\rho_{j}) \ast f, & \text{ if } j \in \mathbb{N} \cup \{0\}
\end{cases}
\end{equation*}
where $\mathcal{F}^{-1}$ denotes the inverse of Fourier transform. For $s\in\R$ and $1\le p, r\le \infty$, the inhomogeneous Besov space is defined by 
\[
B_{p,r}^{s}(\R^d) := \{f \in \mathcal{S}': \hspace{1mm} \lVert f \rVert_{B_{p,r}^{s}(\mathbb{R}^{d})} < \infty \},
\]
 where   
\begin{equation*}
\lVert f \rVert_{B_{p,r}^{s}(\mathbb{R}^{d})} :=  \lVert 2^{sm} \lVert \Delta_{m} f \rVert_{L^{p}(\mathbb{R}^{d})} \rVert_{l_{m}^{r}(\mathbb{N} \cup \{0, -1\})}.  
\end{equation*} 
We also define the homogeneous Littlewood-Paley operators by 
\[
\dot{\Delta}_{j}f = \mathcal{F}^{-1}(\rho_{j}) \ast f, \quad  j \in \mathbb{Z}, 
\]
and the homogeneous analogue by 
\[
\lVert f \rVert_{\dot{B}_{p,r}^{s}(\mathbb{R}^{d})} :=  \lVert 2^{sm} \lVert \dot{\Delta}_{m} f \rVert_{L^{p}(\mathbb{R}^{d})} \rVert_{l_{m}^{r}(\mathbb{Z})}.
\]
 For further details, see \cite[Chapter 2]{BCD11}. 

For $0<s<1$, the homogeneous Besov seminorm admits an equivalent characterization of a form in \eqref{W:s,p} as follows. Let
\begin{equation*}
\tau_{z} u (x) := u(x-z) \qquad \forall \, x, z \in \mathbb{R}^{d}. 
\end{equation*}
Let $\mathcal S'_h(\mathbb R^d)$ denote the space of tempered distributions \(u\) satisfying
\[
\lim_{j\to-\infty}
\left\|\mathcal F^{-1}\big(\chi(2^{-j}\cdot)\widehat u\big)
\right\|_{L^\infty(\mathbb R^d)}=0.
\]
By \cite[Theorem 2.36]{BCD11}, for $0<s<1$, $1\le p, r\le \infty$, and $u\in\mathcal S'_h(\mathbb R^d)$, we have
\begin{equation}\label{B:p,r,s}
\lVert u \rVert_{\dot{B}_{p,r}^{s}(\mathbb{R}^{d})} \approx \left\lVert \frac{ \lVert \tau_{-y} u - u \rVert_{L^{p}(\mathbb{R}^{d})}}{ \lvert y \rvert^{s}} \right\rVert_{L^{r}(\mathbb{R}^{d}; \frac{dy}{\lvert y \rvert^{d}})}, 
\end{equation}
where $A\approx B$ implies the existence of constants $C_{1}, C_{2} > 0$ such that $C_{1} A \leq B \leq C_{2} A$. For an extension to the case $s= 1$ of \eqref{B:p,r,s}, that is actually related to the Zygmund class of functions, we refer to \cite[Theorem 2.37]{BCD11}. 

We know that 
\begin{subequations}\label{Besov:Lp}
\begin{align}
\dot{B}_{p,p}^{0} (\mathbb{R}^{d}) \hookrightarrow L^{p} (\mathbb{R}^{d}) \qquad &\text{ if } p \in [1,2], \label{Besov:Lp:a}\\
L^{p} (\mathbb{R}^{d})  \hookrightarrow \dot{B}_{p,2}^{0} (\mathbb{R}^{d})  \qquad &\text{ if } p \in (1,2], \label{Besov:Lp:c}\\
\dot{B}_{p,2}^{0}(\mathbb{R}^{d}) \hookrightarrow   L^{p}(\mathbb{R}^{d}) \qquad & \text{ if } p \in [2,\infty),    \label{Besov:Lp:d} \\ 
L^{p}(\mathbb{R}^{d}) \hookrightarrow \dot{B}_{p,p}^{0}(\mathbb{R}^{d}) \qquad & \text{ if } p \in [2,\infty)   \label{Besov:Lp:b} 
\end{align}
\end{subequations}
(e.g. \cite[Lemma 3.2.11]{Y26}). More generally, for any $s\in \R$ and $1\le p, r_1, r_2\le \infty$ with $r_1\le r_2$, we have $\dot{B}_{p,r_{1}}^{s} (\mathbb{R}^{d}) \hookrightarrow \dot{B}_{p,r_{2}}^{s}(\mathbb{R}^{d})$. Particularly, for $0<s<1$ and $1\le p\le r<\infty$, by \eqref{W:s,p} and \eqref{B:p,r,s}, 
\[
\|u\|_{\dot B^s_{p,r}(\mathbb R^d)}
\lesssim\|u\|_{\dot B^s_{p,p}(\mathbb R^d)}
\approx\|u\|_{\dot W^{s,p}(\mathbb R^d)}, \quad \forall \,  u\in C_c^{\infty}(\R^d);  
\]
here, by $A \lesssim B$ we indicated the existence of a constant $C > 0$ of dependence only on fixed parameters such that $A \leq CB$. 

This observation motivates us to investigate CKN inequalities involving Besov seminorms with $r\ge p$. In the unweighted setting, this may give stronger estimates than their fractional Sobolev counterparts. 

Next, we recall two classical approaches to defining Besov spaces on subsets of $\mathbb R^d$. The first is by restriction of functions in Besov spaces on $\mathbb R^d$.
Let $\Omega\subset\R^d$ be an open set and $s>0, 1\le p, r \le \infty$. We define  
\[
B^s_{p,r}(\Omega)
:=
\left\{
u=U|_\Omega
\text{ for some }U\in B^s_{p,r}(\mathbb R^d)
\right\},
\]
equipped with the restriction norm
\be\label{eqD_B_R}
\|u\|_{B^s_{p,r}(\Omega)}^{\mathrm{res}}
:=
\inf_{\substack{U\in B^s_{p,r}(\mathbb R^d)\\
U|_\Omega=u}}
\|U\|_{B^s_{p,r}(\mathbb R^d)}. 
\ee 
The corresponding Besov seminorm is defined by 
\[
   \|u\|_{\dot{B}^s_{p,r}(\Omega)}^{\mathrm{res}}
:=
\inf_{\substack{U\in \dot{B}^s_{p,r}(\mathbb R^d)\\
U|_\Omega=u}}
\|U\|_{\dot{B}^s_{p,r}(\mathbb R^d)}.
\]
The second definition is based on  the modulus of smoothness (see, e.g., \cite[Equation~(4.28)]{DeVore}). Let $\Omega\subset \R^d$ be a measurable set. For any $y \in \mathbb{R}^{d}$, denote
\begin{equation}\label{Def:Omega:y}
\Omega_{y} := \{ x \in \Omega:\, x+ y \in \Omega\}.  
\end{equation}
Let $0<s<1$, and $1\leq p,r\leq\infty$. 
For $u\in L^p(\Omega)$, denote the first-order modulus of smoothness by 
\begin{equation}\label{Def:omega:p}
\omega_p(u,t;\Omega)
    :=\sup_{|y|<t}
    \|\tau_{-y}u-u\|_{L^p(\Omega_y)},
    \qquad t>0,    
\end{equation}
and set
\begin{equation}\label{eqD_B_C}
    [u]_{B^s_{p,r}(\Omega)}
    :=\|t^{-s}\omega_p(u, t;\Omega)\|_{L^r(0, \infty; t^{-1}dt)}.
\end{equation}
The corresponding Besov norm is given by  
\be\label{eqD_B_C_1}
   \|u\|_{B^s_{p, r}(\Omega)}^{\mathrm{mod}}:=\|u\|_{L^p(\Omega)}+[u]_{B^s_{p,r}(\Omega)}.
\ee
In this paper, by a Lipschitz set we mean an open set with Lipschitz boundary, without assumption of connectedness. 
When $\Omega$ is a bounded Lipschitz set, the norms $\|u\|_{B^s_{p, r}(\Omega)}^{\mathrm{mod}}$ and $\|u\|_{B^s_{p, r}(\Omega)}^{\mathrm{res}}$ are equivalent (see \cite{Dispa} and \cite[Proposition~9]{DNS}). Analogous norms were defined for all $s > 0$ in \cite{DNS, Dispa}, not just $s \in (0,1)$; we elaborate on this in Remark~\ref{Rem:Besov:general:s} for completeness. 


To introduce a weighted Besov seminorm that is analogous to the weighted fractional Sobolev seminorm (\ref{Weighted:W:s,p}), we first give a characterization of Besov spaces on subsets of $\R^d$ motivated by \eqref{B:p,r,s}. 
  Let $\Omega \subset \mathbb{R}^{d}$ be a measurable set, $1\le p, r\le \infty$, and $0<s < 1$. 
For a measurable function $u:\Omega\to \R$, we define
\begin{equation}\label{Besov:bdd:dom}
\lVert u \rVert_{\dot{B}_{p,r}^{s}(\Omega)}:=\left\lVert \frac{ \lVert \tau_{-y} u - u \rVert_{L^{p}(\Omega_{y})}}{\lvert y \rvert^{s}} \right\rVert_{L^{r}(\mathbb{R}^{d}; \frac{dy}{\lvert y \rvert^{d}})}.     
\end{equation}
The corresponding Besov norm is defined by
\begin{equation}\label{Def:norm:B:p:r:s:Omega}
\|u\|_{B_{p, r}^s(\Omega)} :=\|u\|_{L^p(\Omega)}+ \|u\|_{\dot{B}_{p, r}^s(\Omega)}.    
\end{equation}
When $\Omega$ is a bounded Lipschitz set, we show  in Lemma~\ref{lemD_B} that the seminorms in (\ref{eqD_B_C}) and (\ref{Besov:bdd:dom}) are equivalent, and 
\[
  B_{p, r}^s(\Omega)=\{u:\Omega\to \R\textrm{ measurable}: \|u\|_{B_{p, r}^s(\Omega)}<\infty \}.
\]
We now introduce a weighted Besov seminorm analogous to (\ref{Besov:bdd:dom}). Let $\alpha_{1}, \alpha_{2} \in \mathbb{R}$ and set 
\begin{equation}\label{Def:alpha}
\alpha := \alpha_{1} + \alpha_{2}. 
\end{equation}
For a measurable function $u:\Omega\to\R$, define
\begin{equation}\label{Weighted:Besov:bdd:dom}
\lVert u \rVert_{\dot{B}_{p,r}^{s,\alpha_1,\alpha_2}(\Omega)} := \left\lVert \frac{ \lVert \lvert x \rvert^{\alpha_{1}} \lvert x+y \rvert^{\alpha_{2}} (\tau_{-y} u - u) \rVert_{L^{p}(\Omega_{y})}}{\lvert y \rvert^{s}} \right\rVert_{L^{r}(\mathbb{R}^{d}; \frac{dy}{\lvert y \rvert^{d}})}.     
\end{equation}
It is clear that $
\|u\|_{\dot B^{s,0,0}_{p,r}(\Omega)}
=\|u\|_{\dot B^s_{p,r}(\Omega)}$. Moreover, when $p=r\in (1, \infty)$, we have $\|u\|_{\dot B^{s,\alpha_1, \alpha_2}_{p,r}(\Omega)}=\|u\|_{\dot{W}^{s, p, \alpha}(\Omega)}$. 

For $1\le p, r<\infty$, this seminorm $\lVert u \rVert_{\dot{B}_{p,r}^{s, \alpha_1, \alpha_2}(\Omega)}$ is finite   for all $u\in C_c^{\infty}(\R^d\setminus\{0\})$ provided that 
\be\label{eqC_a}
-\frac{d}{p}<\alpha_1, \alpha_2<s, 
\ee
where $\alpha_{1}, \alpha_{2}>-d/p$ is to assure the  integrability of the weights $|x|^{\alpha_1p}$ and $|x|^{\alpha_2p}$ in bounded domains, 
 whereas $\alpha_{1}, \alpha_{2} < s$ is to ensure the integrability of the function at infinity in \eqref{Weighted:Besov:bdd:dom} when $\Omega$ is unbounded. 
If in addition
\begin{equation}\label{Extra:cond}
s - 1 - \frac{d}{p} < \alpha_{1} + \alpha_{2},
\end{equation}
then $\lVert u \rVert_{\dot{B}_{p,r}^{s,\alpha_1,\alpha_2}(\Omega)}$ is finite   for any $u\in C_c^{\infty}(\R^d)$. 

\subsection{Main results}
We are now ready to present our CKN inequalities to Besov spaces on $\R^d$ or cones.  

Let $d\ge 1$ be an integer, $\tau, p, q, r, \gamma, \alpha_1, \alpha_2, \beta, a\in\R$ and $\alpha=\alpha_1+\alpha_2$. Consider the following conditions.
\begin{equation}\label{eqC_1}
  \tau, q>0, \quad r\ge p\ge 1, \quad 0<s<1, \quad 0\le a\le 1, 
\end{equation}
 \begin{equation}\label{eqC_2}
 \frac{2}{p}+\frac{\alpha}{d}>0, \quad \alpha<2s,
    \end{equation}
     \begin{equation}\label{eqC_3}
      \frac{1}{\tau}+\frac{\gamma}{d}=a\Big(\frac{1}{p}+\frac{\alpha-s}{d}\Big)+(1-a)\Big(\frac{1}{q}+\frac{\beta}{d}\Big), 
    \end{equation}
     \begin{equation}\label{eqC_4}
     \gamma \le a\alpha+(1-a)\beta, 
    \end{equation}
     \begin{equation}\label{eqC_5}
     \frac{1}{\tau}\le \frac{a}{r}+\frac{1-a}{q} \quad \textrm{ if } a=0 \textrm{ or } a=1 \textrm{ or }\frac{1}{\tau}+\frac{\gamma}{d}=\frac{1}{p}+\frac{\alpha-s}{d}=\frac{1}{q}+\frac{\beta}{d}, 
    \end{equation}
     \be\label{eqC_7}
      \frac{1}{r}\ge \frac{1}{p}-\frac{s}{d}. 
      \ee
   Condition (\ref{eqC_2}) is equivalent to the existence of a decomposition $\alpha=\alpha_1+\alpha_2$ satisfying (\ref{eqC_a}). 
    
Let
$
\mathbb{S}^{d-1}:= \{x\in \mathbb{R}^{d}\ |\ |x|=1\}
$
be the unit sphere in $\mathbb{R}^{d}$.
For  a nonempty relatively open set $\Omega\subset\mathbb{S}^{d-1}$ with  Lipschitz boundary, define
\begin{equation}\label{eq_cone}
   K:=\{rx\mid r\ge 0,  \    x\in \Omega\}. 
\end{equation}
Particularly, $K=\R^d$ when  $\Omega=\bS^{d-1}$.  
\begin{thm}\label{thm1_1}
   Let $d\ge 1$, 
   and  $K$ be defined by (\ref{eq_cone}). 
   Let $\tau, p, q, r, s, a, \gamma, \alpha_1, \alpha_2, \beta \in \mathbb{R}$ satisfy (\ref{eqC_1}) and (\ref{eqC_7}), with $\alpha=\alpha_1+\alpha_2$ and $1/\tau+\gamma/d\ne 0$. 
    
 \noindent a. Sufficiency: If (\ref{eqC_3})-(\ref{eqC_5}) hold, then there exists a constant $C>0$, depending only on $\tau, p, q, r, s, a, \gamma, \alpha_1, \alpha_2, \beta$, and $K$,  such that the following hold:
 
 \medskip
 
   (i) If  $\frac{1}{\tau}+\frac{\gamma}{d}>0$, then 
     \be\label{eqCF}
 \||x|^{\gamma}u\|_{L^{\tau}(K)}\le 
       C\|u\|_{\dot{B}^{s,\alpha_1,\alpha_2}_{p, r}(K)}^a\||x|^{\beta}u\|_{L^q(K)}^{1-a}, \quad \forall \, u\in C^{\infty}_c(\R^d). 
\ee

(ii) If $\frac{1}{\tau}+\frac{\gamma}{d}<0$, then (\ref{eqCF}) holds for all $u\in C^{\infty}_c(\R^d\setminus\{0\})$. 

\medskip

\noindent b. Necessity: Assume in addition that $\alpha_1,\alpha_2$ satisfy (\ref{eqC_a}). If (\ref{eqCF}) holds for all $u$ in the corresponding class specified in (i) or (ii), then  \eqref{eqC_3}-\eqref{eqC_5} hold.    
\end{thm}

\begin{thm}\label{thm1_2}
Let $d \ge 1$, and  $K$ be given by (\ref{eq_cone}). Let $\tau, p, q, s, a, r, \gamma, \alpha_1, \alpha_2, \beta \in \mathbb{R}$ satisfy (\ref{eqC_1}),  \eqref{eqC_3}, \eqref{eqC_4}, with $\alpha=\alpha_1+\alpha_2$, 
\begin{equation}\label{Thm:2.3:hypo:a}
\frac{1}{\tau} + \frac{\gamma}{d} = 0,    
\end{equation}
and 
\begin{equation}\label{eqB_1_0}
\frac{1}{\tau}\le \frac{a}{r}+\frac{1-a}{q}.  \end{equation}
Let $\mu=\tau$ if $\tau>1$, and let $\mu>1$ be arbitrary if $0<\tau\le 1$.   Then there exists a constant $C>0$, depending only on $\tau, \mu, p, q, r, s, a, \gamma, \alpha_1, \alpha_2, \beta$, and $K$, such that for any $u \in C_{c}^{1} (\mathbb{R}^{d})$ and $R>0$, the following hold. 
\begin{enumerate}
\item[(i)] If $\supp u \subset B_{R}(0)$, then 
\begin{equation}\label{Thm:2.3:claim:a}
\left( \int_{K\cap B_{R}(0)} \frac{ \lvert x \rvert^{\gamma \tau}}{\ln^{\mu} (\frac{4R}{\lvert x \rvert})} \lvert u(x) \rvert^{\tau} dx \right)^{\frac{1}{\tau}} \leq C \lVert u \rVert_{\dot{B}_{p,r}^{s,\alpha_1,\alpha_2}(K)}^{a} \lVert \, \lvert x \rvert^{\beta} u \rVert_{L^{q}(K)}^{1-a}.
\end{equation}
\item[(ii)] If $\supp u \cap B_{R}(0) = \emptyset$, then 
\begin{equation}\label{Thm:2.3:claim:b}
\left( \int_{K\setminus B_{R}(0)} \frac{ \lvert x \rvert^{\gamma \tau}}{\ln^{\mu} (\frac{4\lvert x \rvert}{R})} \lvert u(x) \rvert^{\tau} dx \right)^{\frac{1}{\tau}} \leq C \lVert u \rVert_{\dot{B}_{p,r}^{s,\alpha_1,\alpha_2}(K)}^{a} \lVert \, \lvert x \rvert^{\beta} u \rVert_{L^{q}(K)}^{1-a}.
\end{equation}
\end{enumerate}
\end{thm}
Theorem \ref{thm1_1} and Theorem \ref{thm1_2} can be viewed as an extension of the CKN inequalities in fractional Sobolev spaces \cite{NS18} to Besov spaces. 
Indeed, when $p=r$, by a change of variables in   (\ref{Weighted:Besov:bdd:dom}), $\|u\|_{\dot{B}^{s, \alpha_1, \alpha_2}_{p, p}(\mathbb{R}^{d})}=\|u\|_{\dot{W}^{s, p, \alpha}(\mathbb{R}^{d})}$ according \eqref{Weighted:W:s,p}.  
When $p\ne r$, the inner and outer integrals in (\ref{Weighted:Besov:bdd:dom}) involve different exponents, which introduces additional difficulties that we must overcome. 
In addition to allowing $r\ge p$, our results accommodate $p=1$ and any $0<q<\infty$. We also establish necessary conditions for (\ref{eqCF}) under the assumptions of Theorem \ref{thm1_1}. 


The proofs of Theorems~\ref{thm1_1} and \ref{thm1_2} rely  on the characterization of Besov spaces on bounded Lipschitz sets and the weighted Besov seminorm defined in 
 \eqref{Weighted:Besov:bdd:dom}. In Theorem \ref{thm1_1}, the necessity of (\ref{eqC_3}) follows from a standard scaling argument, and (\ref{eqC_4}) is established by estimating the weighted Besov seminorm of translated test functions. The proof of the necessity of (\ref{eqC_5}) is more delicate and requires careful estimates of the weighted Besov seminorms of a family of suitably chosen test functions. 

The proofs of the sufficiency part of Theorem \ref{thm1_1} and Theorem \ref{thm1_2} follow the general strategy used in \cite{NS18}. To adapt the approach to Besov spaces, we establish a Gagliardo-Nirenberg-Sobolev interpolation inequality in Besov spaces allowing $0<q<\infty$ (Proposition \ref{Prop:GN}). We also extend a nonlinear Poincar\'{e} inequality established in \cite{LY23} to Besov spaces and determine the sharp range of parameters for which it holds (Theorem \ref{thmBP}). Combining these results, we obtain a local interpolation inequality involving nonlinear averages on bounded Lipschitz sets (Corollary \ref{corS_1}), which plays  an important role in the proofs of Theorem \ref{thm1_1} and Theorem \ref{thm1_2}.  

The paper is organized as follows. In Section \ref{sec_2}, we collect some basic results on Besov spaces and establish the Gagaliardo-Nirenberg-Sobolev  inequality involving Besov spaces. In Section \ref{sec_3}, we prove a nonlinear Poincar\'{e} inequality in Besov spaces and derive a local interpolation inequality involving nonlinear averages. We prove Theorem \ref{thm1_1} in Section \ref{sec_4} and Theorem \ref{thm1_2} in Section \ref{sec_5}. The appendix contains the proofs of several auxiliary results from Section \ref{sec_2} (Lemmas~\ref{lemD_B},  \ref{lemD_E}, \ref{lemS_1}, and \ref{Embedding:cpt}), together with an alternative proof of the sufficiency part of Theorem \ref{thmBP}. 

\section{Sobolev embeddings in Besov space}\label{sec_2}

In this section, we introduce some basic embeddings related to Besov spaces.  
We first show that the Besov seminorm $\|u\|_{\dot{B}_{p, r}^s(\Omega)}$ defined in (\ref{Besov:bdd:dom}) is equivalent to $[u]_{B_{p, r}^s(\Omega)}$ defined by (\ref{eqD_B_C}). 
\begin{lem}\label{lemD_B}
Let $d\geq1$, $0<s<1$, $1\leq p,r\leq\infty$,
and let $\Omega\subset\mathbb{R}^d$ be a bounded
Lipschitz set. Then there exists a constant $C\ge 1$, depending only on
$d,s,p,r$ and $\Omega$, such that
\begin{equation}\label{eqD_B_0}
    C^{-1}[u]_{B^s_{p,r}(\Omega)}
    \leq \|u\|_{\dot B^s_{p,r}(\Omega)}
    \leq C[u]_{B^s_{p,r}(\Omega)}
    \qquad \forall\,u\in \dot{B}_{p,r}^{s}(\Omega).
\end{equation}
Consequently,
\[
  \|u\|_{B^s_{p, r}(\Omega)}\asymp\|u\|_{B^s_{p, r}(\Omega)}^{\mathrm{mod}}\asymp\|u\|_{B^s_{p, r}(\Omega)}^{\mathrm{res}}.
\]
\end{lem}
The proof is given in Appendix~\ref{secA_D}.

\medskip

 Next, we give an extension  result for the Besov spaces on bounded Lipschitz set. 
 By Stein's extension theorem
(see, e.g., \cite[Theorem~2.3 and Proposition~2.17(b)]{JK}), for $s>0$ and $1\le p, r, q\le \infty$, 
there exists a bounded linear extension operator $E$ from $B^s_{p, r}(\Omega)\cap L^q(\Omega)$ to $B^s_{p, r}(\R^d)\cap L^q(\R^d)$.  
 When $0<s<1$,
we show the extension operator can be chosen to be simultaneously
bounded on $L^q$ for every $0<q\leq\infty$.
\begin{lem}\label{lemD_E}
Let $d\ge 1$ and $\Omega\subset\mathbb{R}^d$ be a bounded Lipschitz
set. Then there exists a linear extension operator $E$ such that for every $0<s<1$, $0<q\le \infty$, $1\le p, r\le \infty$, and $u\in B^s_{p, r}(\Omega)\cap L^q(\Omega)$,  $Eu|_\Omega=u$ and
\begin{equation}\label{eqD_E_1}
    \|Eu\|_{B^s_{p,r}(\mathbb{R}^d)}
    \leq C\|u\|_{B^s_{p,r}(\Omega)},\quad 
    \|Eu\|_{L^q(\mathbb{R}^d)}
    \leq C\|u\|_{L^q(\Omega)}
\end{equation}
for some constant $C>0$ depending only on $d, \Omega, s, p, r, q$. 
\end{lem}
%
The proof of Lemma \ref{lemD_E} is given in Appendix~\ref{secA_E}. 

Next, we invoke the Sobolev embedding for Besov spaces. The proof follows from classical Sobolev embedding theorems for Besov spaces on $\R^d$ and extension operator arguments. We state the results here and give the proof in the appendix for readers' convenience. 
\begin{lem}\label{lemS_1}
Let $d\geq 1$, $1\leq p,t,r\leq\infty$, $s>0$,
and let $\Omega=\R^d$ or $\Omega\subset\mathbb{R}^d$ be a bounded
Lipschitz set. If $\Omega=\R^d$, assume $p\le t$.  Then there exists a constant $C>0$, depending only on
$d,s,p,r,t$ and $\Omega$, such that
\begin{equation}\label{eqS_1}
    \|u\|_{L^t(\Omega)}
    \leq C\|u\|^{\mathrm{res}}_{B^s_{p,r}(\Omega)}
    \qquad \forall\,u\in B^s_{p,r}(\Omega)
\end{equation}
if and only if one of the following holds:
\begin{enumerate}
    \item[(i)]
    $\displaystyle s>d\left(\frac1p-\frac1t\right)$;
    \item[(ii)]
    $\displaystyle s=d\left(\frac1p-\frac1t\right)$,
    $r\leq t<\infty$;
    \item[(iii)]
    $\displaystyle s=\frac dp$, $t=\infty$, and $r=1$.
\end{enumerate}

Moreover, if $\Omega=\R^d$ and (ii) or (iii) holds, then there exists a constant $C> 0$, depending only on $d, s, p, r$, and $t$ such that 
\be\label{eqS_2}
  \|u\|_{L^t(\R^d)}
    \leq C\|u\|_{\dot{B}^s_{p,r}(\R^d)}
    \qquad \forall\,u\in B^s_{p,r}(\mathbb{R}^{d}).
\ee
\end{lem}
The proof of Lemma \ref{lemS_1} is in Appendix~\ref{Sec:A.1}.
\begin{prop}\label{Prop:GN}
Let  $d\ge 1$, and 
  \be\label{eqS_2_1}
  0<q, \tau\le \infty,  \quad 1\le p, r\le \infty, \quad 0<s<1, \quad 0\le a<1,
  \ee
  satisfy
  \be\label{eqS_2_2}
     \frac{1}{\tau}=a \left(\frac{1}{p}-\frac{s}{d} \right)+\frac{1-a}{q}.
  \ee
If $q=\tau<\infty$ and $0<a<1$, in addition assume $r\le \tau$. 
Then, except the case 
\begin{equation}\label{Prop:2.1:except}
q = \tau = \infty, \quad a > 0,\quad r>1,     
\end{equation}
there exists a constant $C>0$, depending only on $d, \tau, p, q, r, a, s$, such that for any $u\in B^s_{p, r}(\R^d)\cap L^q(\R^d)$, 
\be\label{eqS_2_I}
  \lVert u \rVert_{L^{\tau} (\mathbb{R}^{d})}\le C \lVert u \rVert_{\dot{B}_{p,r}^{s} (\mathbb{R}^{d})}^{a} \lVert u \rVert_{L^{q}(\mathbb{R}^{d})}^{1-a}. 
\ee
\end{prop}
\begin{proof}[Proof of Proposition~\ref{Prop:GN}]
Without loss of generality, assume $u\ne 0$. 
If $a = 0$, then by (\ref{eqS_2_2}) we have $\tau = q$, and the result is obvious. In the rest of this proof we assume $a \in (0,1)$.  Let $C>0$ denote a constant depending only on $d, \tau, p, q, r, a, s$ that may vary from line to line. 
  
 \noindent 1.  We first consider the case $q\ge \tau$. 
 
 If $q=\tau=\infty$. By (\ref{eqS_2_2}) and (\ref{Prop:2.1:except}), we have $r=1$ and $p=d/s$. By Lemma~\ref{lemS_1}(iii), we have 
 \[
\|u\|_{L^\infty(\mathbb R^d)}
=\|u\|_{L^\infty(\mathbb R^d)}^a
\|u\|_{L^\infty(\mathbb R^d)}^{1-a}
\lesssim \|u\|_{\dot B^{d/p}_{p,1}(\mathbb R^d)}^a
\|u\|_{L^\infty(\mathbb R^d)}^{1-a}.
\]
So (\ref{eqS_2_I}) holds.

If $0<q=\tau<\infty$ and $0<a<1$, then by (\ref{eqS_2_2}), we have 
\[
  0<\tau=q=p^*:=\frac{dp}{d-ps}.
\]
By assumption, $r\le \tau=p^*$. By lemma \ref{lemS_1}(ii), we have 
\[
  \|u\|_{L^{\tau}(\R^d)}=\|u\|_{L^{p^*}(\R^d)}^a\|u\|_{L^{q}(\R^d)}^{1-a}\lesssim     \|u\|_{\dot{B}^s_{p, r}(\R^d)}^{a}\|u\|_{L^{q}(\R^d)}^{1-a}.
\]
Next, suppose $\tau<q\le \infty$. By (\ref{eqS_2_2}), we have 
\begin{equation}\label{Pf:Prop:2.1:a}
0 \leq\frac{1}{q}< \frac{1}{\tau}< \frac{1}{p^*}=\frac{1}{p}-\frac{s}{d}<\frac{1}{p}\le 1.
\end{equation}
As $\tau<\infty$, we have $\frac{1}{p}-\frac{s}{d}>0$, and  $p^*>p$. 
By the Sobolev embedding into Lorentz spaces (see, e.g., \cite[Theorem~2]{CL}) and Bernstein's inequality, we have 
\[
\dot B^s_{p,r}(\mathbb R^d)
\hookrightarrow L^{p^*,\infty}(\mathbb R^d),
\]
where $L^{p^*,\infty}(\mathbb R^d)$ is the weak $L^{p^*}$ space. 
Note $p^*<\tau<q$ and $1/\tau=a/p^*+(1-a)/q$, by the interpolation inequality between weak Lebesgue spaces, we have 
\[
\|u\|_{L^{\tau}(\R^d)}\lesssim \|u\|_{L^{p^*, \infty}(\R^d)}^a\|u\|_{L^{q, \infty}(\R^d)}^{1-a}\lesssim \|u\|_{L^{p^*, \infty}(\R^d)}^a\|u\|_{L^{q}(\R^d)}^{1-a}\lesssim     \|u\|_{\dot{B}^s_{p, r}(\R^d)}^{a}\|u\|_{L^{q}(\R^d)}^{1-a}.
\]
%
So (\ref{eqS_2_I}) holds. 
    
    \medskip
      
\noindent 2. In the following we assume that
\be\label{eqS_2_0}
      0<q<\tau\le \infty, \quad 0<a<1.
      \ee
  
  \noindent Case 1. 
  \[
  1\le q<\tau, \quad 1\le p\le \tau.
  \]
This part follows from the general approach in Besov space techniques such as \cite[Theorems 3.3.1 and 3.3.3]{Y26}. Since $q<\tau$ and $0<a<1$, by (\ref{eqS_2_2}), we have 
\begin{equation}\label{Prop:GN:pf:c}
s > d \left( \frac{1}{p} - \frac{1}{\tau} \right).
\end{equation}
Since $u\in L^q(\mathbb R^d)$ with $1\leq q<\infty$, we have $u=\sum_{j\in\mathbb Z}\dot\Delta_j u$. 
For any $M\in\mathbb Z$, applying Bernstein's inequality with $q\leq\tau$ and $p\leq\tau$, followed by Hölder's inequality with $1/r+1/r'=1$, we obtain
\begin{align*}
\lVert u \rVert_{L^{\tau} (\mathbb{R}^{d})} \lesssim& \sum_{j=-\infty}^{M} 2^{jd(\frac{1}{q} - \frac{1}{\tau})} \lVert \dot{\Delta}_{j} u \rVert_{L^{q} (\mathbb{R}^{d})} + \sum_{j=M+1}^{\infty} 2^{jd( \frac{1}{p} - \frac{1}{\tau})} 2^{-js} 2^{js} \lVert \dot{\Delta}_{j} u \rVert_{L^{p}(\mathbb{R}^{d})} \\
\lesssim& \sum_{j=-\infty}^{M} 2^{jd( \frac{1}{q} - \frac{1}{\tau})} \lVert u \rVert_{\dot{B}_{q,\infty}^{0}(\mathbb{R}^{d})} + \left( \sum_{j=M+1}^{\infty} 2^{j(d(\frac{1}{p} - \frac{1}{\tau} ) - s) r'} \right)^{\frac{1}{r'}}  \lVert u \rVert_{\dot{B}_{p,r}^{s}(\mathbb{R}^{d})}.
\end{align*}
We know $L^{q} (\mathbb{R}^{d}) \hookrightarrow \dot{B}_{q,\infty}^{0} (\mathbb{R}^{d})$ (e.g. \cite[Lemma 3.2.12]{Y26}). By this,  \eqref{Prop:GN:pf:c} and the fact that
\begin{equation*} 
\sum_{j=-\infty}^{m} \lambda^{j} \lesssim \lambda^{m+1} \,\,\, \text{ if } \lambda > 1 \quad\text{ and }\quad \sum_{j=n}^{\infty} \lambda^{j} \lesssim \lambda^{n-1} \,\,\, \text{ if }\lambda \in (0,1) 
\end{equation*}     
for any $m, n \in \mathbb{R}$ (e.g. \cite[Equation (2.4)]{Y26}),  we continue to bound by 
\begin{equation}\label{Prop:GN:pf:a}
\lVert u \rVert_{L^{\tau} (\mathbb{R}^{d})} \lesssim 2^{Md(\frac{1}{q} - \frac{1}{\tau})} \lVert u \rVert_{L^{q}(\mathbb{R}^{d})} + 2^{M (d( \frac{1}{p} - \frac{1}{\tau} ) - s)} \lVert u \rVert_{\dot{B}_{p,r}^{s}(\mathbb{R}^{d})}.
\end{equation}
Let \[
M=
\left\lfloor
\frac{
\log_2\left(
\|u\|_{\dot B^s_{p,r}}/\|u\|_{L^q}
\right)}
{d(1/q-1/p)+s}
\right\rfloor.
\]We have  
\begin{equation*}
\lVert u\rVert_{L^{\tau} (\mathbb{R}^{d})} \overset{\eqref{Prop:GN:pf:a}}{\lesssim}\left( \frac{ \lVert u \rVert_{\dot{B}_{p,r}^{s}}}{ \lVert u \rVert_{L^{q}}} \right)^{\frac{ d( \frac{1}{q} - \frac{1}{\tau})}{d(\frac{1}{q} - \frac{1}{p} ) + s}} \lVert u \rVert_{L^{q}} \approx \lVert u \rVert_{\dot{B}_{p,r}^{s}}^{\frac{ d(\frac{1}{q} -\frac{1}{\tau})}{d( \frac{1}{q} -\frac{1}{p} ) + s}} \lVert u \rVert_{L^{q}}^{1- \frac{d(\frac{1}{q} - \frac{1}{\tau})}{d(\frac{1}{q} - \frac{1}{p} ) + s}}. 
\end{equation*}
Note  \eqref{eqS_2_2} gives that $a = \frac{d( \frac{1}{q} - \frac{1}{\tau})}{d(\frac{1}{q} - \frac{1}{p} + s}$. The above implies (\ref{eqS_2_I}). 

\medskip

\noindent Case 2.   
     \be\label{eqS_2_4}
     0<q<1<\tau, \quad 1\le p\le \tau.
     \ee
     By (\ref{eqS_2_2}) and (\ref{eqS_2_4}), we have 
     \be
       \frac{1}{p}-\frac{s}{d}<\frac{1}{\tau}<1<\frac{1}{q}.
     \ee
     So there exists some $0<\lambda<1$ and $0<\mu<1$, such that 
     \be\label{eqS_I_2}
        \frac{1}{\tau}=\lambda\left(\frac{1}{p}-\frac{s}{d} \right)+(1-\lambda),
    \quad 
       1=\frac{\mu}{\tau}+\frac{1-\mu}{q}.
     \ee
     Thus, 
     \[
       \frac{1}{\tau}=\lambda\left(\frac{1}{p}-\frac{s}{d} \right)+(1-\lambda)(\frac{\mu}{\tau}+\frac{1-\mu}{q}).
     \]
     Since $0<\lambda, \mu<1$, we have $0<(1-\lambda)\mu<1$. The above gives
     \[
       \frac{1}{\tau}=\frac{\lambda}{1-(1-\lambda)\mu}\left(\frac{1}{p}-\frac{s}{d} \right)+\frac{(1-\lambda)(1-\mu)}{1-(1-\lambda)\mu}\frac{1}{q}.
     \]
     Comparing this with (\ref{eqS_2_2}), we have 
     \be\label{eqS_2_5}
       a=\frac{\lambda}{1-(1-\lambda)\mu}, \quad 1-a=\frac{(1-\lambda)(1-\mu)}{1-(1-\lambda)\mu}.
     \ee
     Since $u\in L^q(\mathbb R^d)\cap L^p(\mathbb R^d)$ and $q<1\leq p$, by interpolation inequality, we have 
     $u\in L^1(\mathbb R^d)$.
     By this and (\ref{eqS_I_2}), applying Case 1 with $a, q$ replaced by $\lambda, 1$ respectively, followed by interpolation inequality, we have $u\in L^{\tau}(\R^d)$, and
     \[
     \begin{split}
         \|u\|_{L^{\tau}(\R^d)} & \lesssim \|u\|_{\dot{B}^s_{p, r}(\R^d)}^{\lambda}\|u\|_{L^1(\R^d)}^{1-\lambda}\lesssim \|u\|_{\dot{B}^s_{p, r}(\R^d)}^{\lambda}(\|u\|_{L^{\tau}(\R^d)}^{\mu}\|u\|_{L^q(\R^d)}^{1-\mu})^{1-\lambda}.
         \end{split}
     \]
     In view of (\ref{eqS_2_5}), we have 
     \[
         \|u\|_{L^{\tau}(\R^d)} \lesssim \|u\|_{\dot{B}^s_{p, r}(\R^d)}^{a}\|u\|_{L^q(\R^d)}^{1-a}. 
     \]
     Combining Case 1 and Case 2, we have established (\ref{eqS_2_I})  for any 
     \be\label{eqS_2_6}
        0<q<\tau\le \infty, \quad 1\le p\le \tau, \quad \tau>1, 
     \ee
     satisfying (\ref{eqS_2_1}) and (\ref{eqS_2_2}). 
     
     \medskip

      \noindent Case 3. 
     \be\label{eqS_2_7}
        0<q< \tau\le p, \quad \tau<\infty. 
     \ee
     By this, (\ref{eqS_2_1}), and (\ref{eqS_2_2}), we have 
     \[
        \frac{1}{p}-\frac{s}{d}<\frac{1}{p}\le \frac{1}{\tau}< \frac{1}{q}.
     \]
     There exists a $\tau_1$ satisfying 
     \[
        \frac{1}{p}-\frac{s}{d}<\frac{1}{\tau_1}\le \frac{1}{p}<\frac{1}{q}, \quad \tau<\tau_1\le \infty, \quad \tau_1>1.
     \]
     So there exists some $a<b_1<1$, such that 
      \be\label{eqS_2_8}
       \frac{1}{\tau_1}=b_1\left(\frac{1}{p}-\frac{s}{d}\right)+\frac{1-b_1}{q}.
     \ee
     Note $1\le p\le \tau_1$ and $0<q<\tau_1$, and we have that $p, q, \tau_1$ satisfy (\ref{eqS_2_6}). By Case 1 and Case 2, (\ref{eqS_2_I}) holds with $\tau, a$ replaced by $\tau_1, b$.  So we have  
     \be\label{eqS_2_9}
\|u\|_{L^{\tau_1}(\mathbb R^d)}
\lesssim \|u\|_{\dot B^s_{p,r}(\mathbb R^d)}^{b_1}
\|u\|_{L^q(\mathbb R^d)}^{1-b_1}.
\ee
    Let $b_2:=a/b_1\in (0, 1)$. By (\ref{eqS_2_2}) and (\ref{eqS_2_8}), we have 
     \[
      \frac{1}{\tau}=\frac{b_2}{\tau_1}+\frac{1-b_2}{q}.
     \]
     By interpolation's inequality  and (\ref{eqS_2_9}), we have 
     \[
     \begin{split}
        \|u\|_{L^{\tau}(\R^d)}  \lesssim \|u\|_{L^{\tau_1}(\R^d)}^{b_2}\|u\|_{L^{q}(\R^d)}^{1-b_2}\lesssim (\|u\|_{\dot{B}^s_{p, r}(\R^d)}^{b_1}\|u\|_{L^q(\R^d)}^{1-b_1})^{b_2}\|u\|_{L^{q}(\R^d)}^{1-b_2}  \lesssim \|u\|_{\dot{B}^s_{p, r}(\R^d)}^{a}\|u\|_{L^{q}(\R^d)}^{1-a}.
        \end{split}
     \]
The proof is finished.
\end{proof}

%
%
%
%

\begin{lem}\label{Embedding:cpt}
Let $\Omega \subset \mathbb{R}^{d}$ be a bounded Lipschitz set, $p \in [1,\infty), r \in [1,\infty]$, and $s \in (0,1)$.
Then, the following compact embedding holds: 
\begin{equation}\label{Embed:cpt}
B_{p,r}^{s}(\Omega) \Subset L^{p}(\Omega), 
\end{equation}  
where we recall $\lVert \cdot \rVert_{B_{p,r}^{s}(\Omega)}$ from \eqref{Def:norm:B:p:r:s:Omega}. 
\end{lem}
For completeness, we leave the proof in Appendix~\ref{Sec:A.2}.

\section{A Nonlinear Poincar\'{e} inequality in Besov spaces}\label{sec_3}

In \cite{LY23}, Li and Yan established a nonlinear Poincar\'{e} inequality in Sobolev spaces, which played an important role in the proof of the anisotropic CKN inequalities. In this section, we extend this result to Besov spaces and establish a sharp range of parameters.  


\begin{thm}\label{thmBP}
Let $d\geq 1$, $1\le r\leq \infty$, $0<s<1$, $1\le p\le \infty$,  and 
$0<\lambda<\infty$.
Let $\Omega\subset \mathbb{R}^{d}$ be a bounded Lipschitz set, and $S\subset \Omega$ be a measurable set of positive measure. 
Then there exists a constant $C>0$,  depending only on $d, s, p, r, \lambda, \Omega$ and $S$, 
such that %
\begin{equation}\label{eqBP_1}
\left\| w-\left(\avint_Sw^{1/\lambda}\right)^{\lambda} \right\|_{ L^p(\Omega) }\leq C  \lVert w \rVert_{ \dot{B}_{p, r}^s(\Omega)} 
\end{equation}
for every nonnegative $w\in \dot{B}^{s}_{p,r}(\Omega)$, 
if and only if one of the following conditions holds: 
\begin{enumerate}
  \item[(i)] $1\le \lambda<\infty$; 
  \item[(ii)]  $0<\lambda<1$ and  $d/(s+d\lambda)< p\le \infty$;
 \item[(iii)] $p=d/(s+d\lambda)$ and  $r\le 1/\lambda$. 
\end{enumerate}
\end{thm}
\noindent \emph{Proof of the sufficiency part of Theorem \ref{thmBP}}

Assume that one of the conditions (i)-(iii) holds. We first prove (\ref{eqBP_1}) for bounded nonnegative functions $w\in \dot{B}^s_{p, r}(\Omega)$. Let $C>0$ denote a constant depending only on $d, s, p, r, \lambda, \Omega$ and $S$, which may vary from line to line.

Suppose  (\ref{eqBP_1}) does not hold. Then there exists a sequence of nonnegative bounded functions $\{w_j \}_{j\in \mathbb{N}} \subset \dot{B}^s_{p, r}(\Omega)$ such that 
\[
  \|w_j-(\avint_{S}w_j^{1/\lambda})^{\lambda}\|_{L^p(\Omega)}> j\|w_j\|_{\dot{B}^s_{p, r}(\Omega)}.
\]
Denote $v_j :=w_j-(\avint_{S}w_j^{1/\lambda})^{\lambda}$. Note $v_j(z)-v_j(x)=w_j(z)-w_j(x)$ for any $x, z\in \Omega$. After normalization, we may assume that 
\be\label{eqBP_4}
   \|v_j\|_{L^p(\Omega)}=1, \quad \|v_j \|_{ \dot{B}_{p, r}^s(\Omega) }<\frac{1}{j}\to 0\quad \textrm{ as }j\to \infty.
\ee

\noindent 1. We first show that, after possibly passing to a subsequence,  there exists a constant $c$ such that  
\be\label{eqBN_1}
  \|c\|_{L^p(\Omega)}=1, \quad \|v_j-c\|_{B^s_{p, r}(\Omega)}\to 0, \quad \textrm{ as }j\to \infty.
\ee
We first consider the case $p<\infty$. By (\ref{eqBP_4}), $\|v_j\|_{B^s_{p, r}(\Omega)}\le 2$ for all $j$. By Lemma~\ref{Embedding:cpt}, there exists a subsequence of $\{v_j\}$, 
 still denoted by $\{v_j\}$, and $v\in L^p(\Omega)$, such that 
\be\label{eqBP_5}
  v_j\to v, \quad \textrm{ in }L^p(\Omega)\textrm{ and almost everywhere (a.e.) in }\Omega
\ee
as $j\to\infty$. By \eqref{eqBP_4}, we have 
\[
  \|v_j\|_{ \dot{B}_{p, r}^s(\Omega) }=\||y|^{-s}\|\tau_{-y}v_j-v_j\|_{L^p(\Omega_y)}\|_{L^r(\R^d; |y|^{-d}dy)}\to 0, \quad \textrm{ as }j\to \infty.
\]
After possibly passing to a further subsequence, we have 
\[
   \lim_{j\to \infty}\|\tau_{-y}v_j-v_j\|_{L^p(\Omega_y)}=0, \quad a.e.\ y\in \R^d.
\]
By (\ref{eqBP_5}),  for every $y\in\R^d$, 
\[
  \begin{split}
    &  |\|\tau_{-y}v_j-v_j\|_{L^p(\Omega_y)}-\|\tau_{-y}v-v\|_{L^p(\Omega_y)}| 
      \le \|(\tau_{-y}v_j-v_j)-(\tau_{-y}v-v)\|_{L^p(\Omega_y)}\\
    &  \le \|\tau_{-y}v_j-\tau_{-y}v\|_{L^p(\Omega_y)}+\|v_j-v\|_{L^p(\Omega_y)} \le 2\|v_j-v\|_{L^p(\Omega)}\to 0 
  \end{split}
\]
as $j\to \infty$. Thus we have $\|\tau_{-y}v-v\|_{L^p(\Omega_y)}=0$ a.e. $y\in \R^d$. This implies that $v=c$ a.e. in $\Omega$ for some constant $c$.

Now assume $p = \infty$. For $R > \text{diam } \Omega$, by H\"{o}lder's inequality and (\ref{eqBP_4}), we have
\begin{equation}\label{case:p:infty}
\lVert v_{j}  - \avint_{\Omega} v_{j} \rVert_{L^{\infty} (\Omega)} \leq \frac{1}{\lvert \Omega \rvert}  \int_{B_{R}(0)}\lVert v_{j} (\cdot + h) - v_{j} (\cdot) \rVert_{L_{x}^{\infty} (\Omega_{h})} dh \lesssim \lVert v_{j} \rVert_{\dot{B}_{\infty,r}^{s}(\Omega)} \to 0 
\end{equation}
as $j\to\infty$. Since $\|v_j\|_{L^{\infty}(\Omega)}=1$, we have $\avint_{\Omega} v_{j} \in [-1,1]$. After passing to a subsequence and relabeling if needed, we may assume that $\avint_{\Omega} v_{j} \to c$ as $j\to\infty$. By this and \eqref{case:p:infty}, we have $v_{j} \to c$ in $L^{\infty}(\Omega)$ as $j\to\infty$.  

In both cases, we have $v_j\to c$ in $L^p(\Omega)$ as $j\to\infty$ and  $\|c\|_{L^p(\Omega)}=1$. By this and (\ref{eqBP_4}), we have 
\begin{align}
\|v_j-c\|_{B_{p, r}^s(\Omega)} 
& \le \|v_j-c\|_{L^p(\Omega)}+\|v_j\|_{\dot{B}_{p, r}^s(\Omega)}
\le  \|v_j-c\|_{L^p(\Omega)}+\frac{1}{j} \to 0 \nonumber 
\end{align}
as $j\to \infty$.  
 So  (\ref{eqBN_1}) holds. 

\medskip

\noindent 2. For any function $f\in L^1(S)$, denote $\bar{f} :=  \avint_{S} f$.  
 If $\lambda=1$, then $v_j=w_j-\bar{w}_j$ and thus $\bar{v}_j=0$. By (\ref{eqBN_1}), we have $\lim_{j\to\infty} \bar{v}_j =c$, and hence $c=0$, which contradicts $\|c\|_{L^p(\Omega)}=1$. Below we assume $\lambda\ne 1$.

\medskip

\noindent Case 1. $\lambda>1$. 

The proof mostly follows that in \cite{LY23}, with modification for the Besov seminorm. We present the details for the sake of completeness. 

Since $\lambda>1$, by H\"{o}lder's inequality, we have 
\begin{equation*}
\bar v_j=\avint_Sw_j-\left(\avint_Sw_j^{1/\lambda}\right)^{\lambda}\ge 0. 
\end{equation*}
By \eqref{eqBN_1}, $\lim_{j\to\infty} \bar{v}_j = c$. Since $\|c\|_{L^p(\Omega)}=1$, we have $c>0$. 

For convenience, we denote 
\be\label{Def:a:j:eta:j}
  a_j:=\avint_Sw_j^{1/\lambda}, \quad \eta_j=w_j^{1/\lambda}-a_j. 
\ee
Passing to a further subsequence and relabeling if necessary, we  have either $a_j\to \alpha \in [0, \infty)$ or $a_j\to \infty$ as $j\to\infty$. If $\lim_{j\to\infty} a_j = \alpha \in [0, \infty)$,  then by (\ref{eqBN_1}),  after passing to a further subsequence and relabeling if necessary, 
\[
w_j=v_j+a_j^{\lambda}\to c+\alpha^{\lambda}, \quad 
  \mbox{a.e. in}\ \Omega
\]
as $j\to\infty$. By Fatou's lemma, 
\[
|S| (c+\alpha^\lambda)^{1/\lambda}=
 \int_{ S }\liminf_{j\to \infty} w_j^{1/\lambda}
\le \liminf_{j\to \infty}\int_{S } w_j^{1/\lambda} = \liminf_{j\to \infty} a_j \lvert S \rvert =  \alpha |S|.
\]
This contradicts that $c>0$. 

In the rest of Case 1, we assume $\lim_{j\to\infty} a_j = \infty$. 
By the definitions of $a_j$ and $\eta_j$, we have 
\begin{equation}\label{eqBP_6}
 v_j= w_j-a_j^{\lambda}=(a_j+\eta_j)^\lambda - (a_j)^\lambda, \quad  0\le  w_j^{1/\lambda} = a_j+\eta_j, \quad \int_{  S }\eta_j=0,\quad \forall\ j\in\mathbb{N}.
\end{equation}
Let
$v_j^+(\theta) := \max\{ v_j(\theta), 0\}$ and  
$v_j^-(\theta) :=\max\{ -v_j(\theta), 0\}$  for 
 $\theta\in \overline \Omega$.
Then $v_j=v_j^+-v_j^-$.
By (\ref{eqBN_1}) and H\"{o}lder's inequality, 
\[
  \|v_j-c\|_{L^1(\Omega)}\le |\Omega|^{1-1/p}\|v_j-c\|_{L^p(\Omega)}\to 0, \quad \textrm{as }j\to \infty.
\]
Since $c>0$, we have
\begin{equation}\label{eqBP_8}
  \|v_j^{+}-c\|_{L^1(\Omega)}\to 0, \quad \|v_j^{-}\|_{L^1(\Omega)}\to 0 
\end{equation}
as $j\to\infty$. 
Since $\lim_{j\to\infty} a_j = \infty$, by (\ref{eqBP_6}) and (\ref{eqBP_8}), using the same arguments as in the proof of \cite[Lemmas 3.1-3.3]{LY23}, we have 
\be\label{eqP_1}
\liminf_{j\to\infty}\int_S(\eta_j^+)^\lambda>0,
\quad
\lim_{j\to\infty}|\{\eta_j>\epsilon\}|=0
\quad\forall \, \epsilon>0.
\ee 

\noindent \textbf{Claim 1}. For every $\epsilon>0$, 
\[
\int_{\Omega }
\left[ (\eta_j-\epsilon)^+\right]^\lambda\to 0, \quad \textrm{ as }j\to \infty.
\]
\noindent\emph{Proof of Claim 1.} 
 Since $\Omega$ is bounded, there is some $R>0$ such that $\Omega\subset B_{R}(0)$.  Set $\xi_j:= \left[ (\eta_j-\epsilon)^+\right]^\lambda$ and $E_j:=\{x\in\Omega\mid \xi_j(x)=0\}$.
By (\ref{eqP_1}),
$|E_j|\to |\Omega|>0$  as $j\to \infty$. 
 Note for $y\in \R^d\setminus B_{2R}(0)$, we have $\Omega_y=\emptyset$. 
By Fubini's theorem and H\"{o}lder's inequality, for sufficiently large $j$, we have for some $C > 0$, 
\be\label{eqP_4_1}
\begin{split}
\int_{\Omega}& \xi_j(x) dx  =\int_{\Omega}\avint_{E_j}(\xi_j(x)-\xi_j(z))dzdx
 \le C\int_{B_{2R}(0)}\int_{\Omega_y}|\xi_j(x)-\xi_j(x+y)|dxdy\\
 & \le C\int_{B_{2R}(0)}\|\tau_{-y}\xi_j-\xi_j\|_{L^p(\Omega_y)}dy\le C\||y|^{s+d/r}\|_{L^{r'}(B_{2R}(0))}\|\xi_j\|_{\dot{B}^s_{p, r}(\Omega)}\le C\|\xi_j\|_{\dot{B}^s_{p, r}(\Omega)}
\end{split}
\ee
where $1/r+1/r'=1$. 
We use the following fact: for any $b, d\ge 0$ and $\lambda>1$, 
\be\label{eqP_4_2}
  |b^{\lambda}-d^{\lambda}|\le |(t+b)^{\lambda}-(t+d)^{\lambda}|, \quad \forall \, t>0.
\ee
Indeed, setting $f(t)=((t+b)^{\lambda}-(t+d)^{\lambda})^2$, we have  
\[
  f'(t)=2\lambda((t+b)^{\lambda}-(t+d)^{\lambda})((t+b)^{\lambda-1}-(t+d)^{\lambda-1})\ge 0.
\]
So $f(t)\ge f(0)$ for all $t>0$ and (\ref{eqP_4_2}) holds. 
Applying (\ref{eqP_4_2}) with 
\begin{equation*}
b=(\eta_j(x+y)-\epsilon)^+, \quad d=(\eta_j(x)-\epsilon)^+ \quad,  t=a_j+\epsilon,     
\end{equation*}
we have 
\begin{align*}
& |\xi_j(x+y)-\xi_j(x)|  \le |(a_j+\epsilon+(\eta_j(x+y)-\epsilon)^+)^{\lambda}-(a_j+\epsilon+(\eta_j(x)-\epsilon)^+)^{\lambda}| \\
&=|\max\{w_j(x+y), (a_j+\epsilon)^{\lambda}\}-\max\{w_j(x), (a_j+\epsilon)^{\lambda}\}|\\
& \le |w_j(x+y)-w_j(x)|= |v_j(x+y)-v_j(x)|.  
\end{align*}
By the definition of $\|\cdot \|_{\dot{B}^s_{p, r}(\Omega)}$, the above implies that  $\|\xi_j\|_{\dot{B}^s_{p, r}(\Omega)}\le \|v_j\|_{\dot{B}^s_{p, r}(\Omega)}$. 

By this, (\ref{eqP_4_1}),  and (\ref{eqBP_4}), we have 
\[
 \begin{split}
   \int_{\Omega}\xi_j(x) dx & \le C\|\xi_j\|_{\dot{B}^s_{p, r}(\Omega)}\lesssim  \|v_j\|_{\dot{B}^s_{p, r}(\Omega)} \to 0,\quad \textrm{as }j\to \infty.
   \end{split}
\]

\bigskip

For every $\epsilon>0$,
we have $\eta_j\le (\eta_j-\epsilon)^+  + \epsilon$.
Thus, 
\[
(\eta_j^+)^\lambda \le 2^{\lambda-1}  \left[ (\eta_j-\epsilon)^+\right]^\lambda
+2^{\lambda-1} \epsilon^\lambda.
\]
It follows by (\ref{eqP_1}) and Claim 1  that
\[
0<\liminf_{j\to\infty}\int_S(\eta_j^+)^\lambda
\leq 2^{\lambda-1}\epsilon^\lambda|S|. 
\]
Send $\epsilon\to 0$, we have a contradiction. So (\ref{eqBP_1}) is established in Case 1.

  \bigskip

\noindent\emph{Case 2.} $0<\lambda<1$. 

\medskip

  
Since $0<\lambda<1$, by H\"{o}lder's inequality, $\bar v_j=\avint_Sw_j-\left(\avint_Sw_j^{1/\lambda}\right)^{\lambda}\le 0$. By this, (\ref{eqBN_1}) and the fact $\|c\|_{L^p(\Omega)}=1$, we have as $j\to\infty$,  
\be\label{eqBP_9}
 \bar v_j=\avint_{S}v_j\to c<0. 
\ee
Fix $\delta>0$ such that $1+\delta\le \min\{2, 1/\lambda\}$.
We use the following elementary inequality from \cite[Equation (38)]{LY23}:  For $0<\lambda<1$, 
\begin{equation}\label{F}
\left| (1+t)^{ 1/\lambda } -1-\frac 1\lambda t\right|\le
C(\lambda, \delta)(|t|^{1+\delta} +|t|^{ 1/\lambda })
\quad \forall\ -1\le t<\infty.
\end{equation}
By the definition of $a_j$, we have 
\begin{equation}\label{G}
w_j^{ 1/\lambda}=(v_j+a_j^{\lambda})^{ 1/\lambda}.  
\end{equation}
By (\ref{eqBP_9}), we have $a_j^{\lambda}=\bar{w}_j-\bar{v}_j>0$ for $j$ sufficiently large. 
Integrating the above over $S$, by (\ref{F}), we have  
\begin{equation}\label{eqBP_10}
  \begin{split}
   0 &= \avint_{S} \Big( \left[  v_j+ a_j^\lambda \right] ^{ 1/\lambda}-a_j\Big) =  a_j\avint_{S} \Big(  \left[ 1+  a_j ^{-\lambda} v_j  \right] ^{ 1/\lambda} -1\Big)\\
        & \le \lambda^{-1} a_j^{1-\lambda}\bar v_j +  Ca_j \avint_{S} \Big( \left| a_j ^{-\lambda} v_j\right|^{1+\delta}+ \left| a_j ^{-\lambda} v_j\right|^{1/\lambda} \Big).
\end{split}
\end{equation} 
By assumption, when $0<\lambda<1$, either (ii) or (iii) holds.  By Lemma~\ref{lemS_1}, we have  $B^s_{p, r}(\Omega)\subset L^{1/\lambda}(\Omega)\subset L^{1+\delta}(\Omega)$. By (\ref{eqBN_1}), for some $C > 0$, 
\begin{equation}\label{eqBP_11}
\|v_j-c\|_{ L^{1+\delta}(\Omega) }\le C\|v_j-c\|_{ L^{1/\lambda}(\Omega) }
\le C\|v_j-c\|_{B^s_{p, r}(\Omega)} \to 0, \quad \textrm{ as }j\to \infty. 
\end{equation}
We deduce from (\ref{eqBP_10}), using 
(\ref{eqBP_9}) and (\ref{eqBP_11}), that for some $C>  0$, 
\[
|c|+o(1)  =-\bar v_j  \le C \Big( a_j^{-\delta\lambda}  \int_\Omega  |v_j|^{1+\delta}+   a_j^{\lambda-1}  \int_\Omega  |v_j|^{1/\lambda}\Big)
 \le C  \left( a_j^{-\delta\lambda} +a_j^{\lambda-1} \right). 
\]
Since $c<0$, $-\delta\lambda<0$ and $\lambda-1<0$, the above implies that $a_j$ is bounded. 
Passing to a subsequence if needed, we have 
$a_j\to \alpha$ as $j\to\infty$ for some $\alpha\in [0, \infty)$.
 By this, (\ref{eqBP_11}), and (\ref{G}), 
\[
\alpha=\lim_{j\to\infty}a_j=
\lim_{j\to \infty}\avint_{S}w_j^{1/\lambda}=\lim_{j\to\infty}\avint_{S}\Big( v_j+ a_j^\lambda \Big)^{ 1/\lambda}= \Big( c+ \alpha^\lambda\Big)^{ 1/\lambda}. 
\]
This implies that $c=0$, contradicting (\ref{eqBP_9}). 
So (\ref{eqBP_1}) is established in Case 2. 

 \medskip
 
 \noindent 3. Finally, 
  for any nonnegative $w\in \dot{B}^s_{p, r}(\Omega)$, let $w_m :=\min\{w, m\}$. Then $w_m\in L^{\infty}(\Omega)$ and  $w_m(x)\uparrow w(x)$ for a.e. $x \in \Omega$ as $m\to\infty$. Since $|w_m(x)-w_m(z)|\le |w(x)-w(z)|$ for any $x, z\in\Omega$, we have $\|w_m\|_{\dot{B}^s_{p, r}(\Omega)}\le \|w\|_{\dot{B}^s_{p, r}(\Omega)}$. Since $w_m$ is bounded, by Steps 1 and 2, (\ref{eqBP_1}) holds for $w_m$ with $C$ independent of $m$. 
By the monotone convergence theorem, we have $\avint_Sw_m^{1/\lambda}\to \avint_Sw^{1/\lambda}$ as $m\to \infty$. If $p<\infty$,  by Fatou's lemma, we have 
\[
\left\| w-\big(\avint_Sw^{1/\lambda}\big)^{\lambda} \right\|_{L^p(\Omega)}\le 
  \liminf_{m\to\infty}\left\| w_m-\big(\avint_Sw_m^{1/\lambda}\big)^{\lambda} \right\|_{L^p(\Omega)}
  \lesssim   \liminf_{m\to\infty}\lVert w_m \rVert_{ \dot{B}_{p, r}^s(\Omega) }\lesssim \|w\|_{\dot{B}^s_{p, r}(\Omega)}.
\]
If $p=\infty$, the above follows from the lower semicontinuity of the $L^{\infty}(\Omega)$-norm under a.e. convergence. The proof is finished.
\qed

\bigskip

\noindent\emph{Proof of necessity part of Theorem \ref{thmBP}.}


\noindent 1. We first show that if $0<\lambda<1$ and (\ref{eqBP_1}) holds for all nonnegative $w\in \dot{B}^s_{p, r}(\Omega)$, then  we necessarily have $p\ge d/(s+d\lambda)$. If $p=\infty$, then this automatically holds. Below we assume $1\le p<\infty$. 

 Since $S\subset \Omega$  has positive Lebesgue measure, 
there exists a density point $\bar{x}$ of $S$.  
By translation, we may assume that $\bar{x}=0$.  
 For sufficiently small $\epsilon>0$,  let $\alpha> 1$ be determined later and set
 \[
   w(x)=\left\{
\begin{array}{ll}
 0,  &   \mbox{if}\ |x|\ge \epsilon,\\  
 \displaystyle \alpha \Big( 1- \frac {|x|}\epsilon\Big),  &   \mbox{if}\ 
|x|\le \epsilon.
\end{array}
\right. 
 \]
 We have
 \be\label{eqBN_2}
   \avint_{S}w^{1/\lambda}dx=
   \alpha^{1/\lambda}|S|^{-1}\int_{S\cap B_{\epsilon}(0)}\Big( 1- \frac {|x|}\epsilon\Big)^{1/\lambda}dx=\alpha^{ 1/\lambda} \epsilon^d |S|^{-1} \int_{ \{|y|\le 1, \ \epsilon y\in S\}} (1-|y|)^{1/\lambda}dy.
 \ee
Since $0$ is a density point of $S$, we have 
\begin{equation}\label{lim:Leb:eps}
\lim_{\epsilon\to 0^+}\frac{|\{|y|\le 1, \ \epsilon y\in S\}|}{\{|y|\le 1\}}=\lim_{\epsilon\to 0^+}\frac{|B_{\epsilon}(0)\cap S|}{|B_{\epsilon}(0)|}=1.   \end{equation}
It follows that 
\begin{equation}\label{Conseq:lim:Leb}
\lim_{\epsilon\to 0^+}\int_{\{|y|\le 1, \ \epsilon y\in S\}}(1-|y|)^{1/\lambda}dy=\int_{ \{|y|\le 1 \}}(1-|y|)^{1/\lambda}dy>0.    
\end{equation}
Choose $\alpha$ so that $\avint_{S}w^{1/\lambda}dx=1$. By (\ref{eqBN_2}) and the above, there exists a constant $C > 0$ such that  
\begin{equation}\label{Bd:alpha}
\alpha\le C \epsilon^{-d\lambda}. 
\end{equation}
Since $w=0$ in $\Omega\setminus B_{\epsilon}(0)$, for sufficiently small $\epsilon$, we have 
\be\label{eqP_5_4}
\left\|w-\big(\avint_S w^{1/\lambda}\big)^\lambda
\right\|_{L^p(\Omega)}=\|w-1\|_{L^p(\Omega)}\ge |\Omega\setminus B_\epsilon|^{1/p}\geq C^{-1}.
\ee
 Let $R>0$ such that  $\Omega\subset B_{R}(0)$. Recalling the definition of $\Omega_{y}$ from \eqref{Def:Omega:y}, we see that $\Omega_y=\emptyset$ if $|y|>2R$. We first consider the case $r<\infty$. Write 
 \[
   \|w\|_{\dot{B}_{p, r}^s}^r =\int_{\R^d}|y|^{-sr-d}|I(y)|^{r/p}dy,\quad \textrm{ where }
   I(y):=\int_{\Omega_y}|w(x+y)-w(x)|^pdx.
 \]
 For any $x\in\Omega_y$, by the definition of $w$,  $w(x+y)-w(x)\ne 0$ only if either  $|x|<\epsilon$ or $|x+y|<\epsilon$. If $|x|<\epsilon$ and $|x+y|<\epsilon$, then $|y|<2\epsilon$, and 
 \[
   |w(x+y)-w(x)|=\alpha\epsilon^{-1}||x+y|-|x||\le \alpha\epsilon^{-1}|y|.
 \]
 If $|x|<\epsilon$ and $|x+y|\ge \epsilon$, then $\epsilon\le |x+y|\le |x|+|y|$, and thus $|\epsilon-|x||\le \min\{\epsilon, |y|\}$. So  
 \[
    |w(x+y)-w(x)|=\alpha\epsilon^{-1}|\epsilon-|x||\le \alpha\epsilon^{-1}\min\{|y|, \epsilon\}.
 \]
 Similarly, if $|x+y|<\epsilon$ and $|x|\ge \epsilon$, then the above also holds. 
 Combining the above estimates we have $|w(x+y)-w(x)|\le C\alpha\epsilon^{-1}\min\{|y|, \epsilon\}$ for all $y\in\R^d$ and $x\in\Omega_y$. Then 
 \[
   I(y)\le C\int_{\Omega_y\cap (B_{\epsilon}(0)\cup B_{\epsilon}(-y))}|\alpha\epsilon^{-1}\min\{|y|, \epsilon\}|^pdx\le C\alpha^p\epsilon^{d-p}\min\{|y|^p, \epsilon^p\}.
 \]
 So we have 
 \[
 \begin{split}
   \|w\|_{\dot{B}_{p, r}^s}^r 
   & \le C\alpha^r\epsilon^{r(d/p-1)}\left(\int_{ \{|y|<2\epsilon \}}|y|^{-sr-d+r}+\epsilon^r\int_{ \{2\epsilon\le |y|\le 2R \}}|y|^{-sr-d}\right)\le C\alpha^r\epsilon^{(d/p-s)r}. 
   \end{split}
 \]
 If $r=\infty$, then the above estimate for $I(y)$ gives 
 \[
\|w\|_{\dot B^s_{p,\infty}(\Omega)}
\le C\alpha\epsilon^{d/p-1}\sup_{y\ne 0}|y|^{-s}\min\{|y|,\epsilon\}
\le C\alpha\epsilon^{d/p-s}.
\]
By (\ref{eqBP_1}), (\ref{Bd:alpha}), (\ref{eqP_5_4}) and the above, we have 
\[
  1\le C\epsilon^{d(\frac{1}{p}-\lambda)-s}.
\]
Send $\epsilon\to 0$, we must have $d(\frac{1}{p}-\lambda)-s\le 0$, i.e. $p\ge d/(s+d\lambda)$. 

\medskip

\noindent 2. Next, assume that $0<\lambda<1$ and $p= d/(s+d\lambda)\ge 1$. We show that if (\ref{eqBP_1}) holds for all nonnegative $w\in \dot{B}^s_{p, r}(\Omega)$, then  we necessarily have $r\le 1/\lambda$.

We use the same example as in Step 2-2 of the proof of Lemma~\ref{lemS_1}  in Appendix~\ref{Sec:A.1}. 
Let $t=1/\lambda$. We have $s=d/p-d/t$. 
Let $\varphi\in C_c^\infty(B_{1}(0)\setminus
\overline{B_{1/2}(0)})$ be a nonnegative nonzero function.
Fix $j_0\in\mathbb{N}$ sufficiently large so that
$B_{2^{-j_0}}(0)\subset\Omega$. For $N\in\mathbb{N}$, define
\[
    w_N(x):=\sum_{j=j_0+1}^{j_0+N}
    2^{jd/t}\varphi(2^jx).
\]
By (\ref{lim:Leb:eps}), we have
\[
\int_S 2^{jd}|\varphi(2^jx)|^t\,dx
=\int_{B_{1} (0)}|\varphi(x)|^t\,dx+o(1)
\quad\text{as }j\to\infty.
\]
Note for any $i\ne j$, $\supp \varphi(2^jx)\cap \supp \varphi(2^ix)=\emptyset$, and $\supp \varphi(2^jx)\subset \Omega$ for all $j_0+1\le j\le j_0+N$ with $j_0$ sufficiently large, we have  
\[
\|w_N\|_{L^t(S)}^t
=\sum_{j=j_0+1}^{j_0+N}
\int_S 2^{jd}|\varphi(2^jx)|^t\,dx
\geq \frac N2\|\varphi\|_{L^t(\mathbb R^d)}^t.
\]
On the other hand, since $s=d/p-d/t$, by the scaling property of the homogeneous Littlewood–Paley operators and Young's inequality for convolution (see Step 2-2 of the proof of Lemma \ref{lemS_1} in Appendix~\ref{Sec:A.1} for details), we have
\[
\|w_N\|_{\dot B^s_{p,r}(\Omega)}\le \|w_N\|_{\dot B^s_{p,r}(\R^d)}
\leq C N^{1/r},
\]
for some constant $C>0$ independent of $N$. 
Since \(w_N=0\) in \(\Omega\setminus B_{2^{-j_0}}(0)\), by (\ref{eqBP_1}), we have 
\be\label{eq3_2_3}
\begin{split}
  & |\Omega\setminus B_{2^{-j_0}}(0)|^{1/p}|S|^{-1/t}\|w_N\|_{L^t(S)}= \|w_N-(\avint_{S}w_N^t)^{1/t}\|_{L^p(\Omega\setminus B_{2^{-j_0}}(0))}\\
  & \le \|w_N-(\avint_{S}w_N^t)^{1/t}\|_{L^p(\Omega)}\le C\|w_N\|_{\dot{B}^s_{p, r}(\Omega)}, 
  \end{split}
\ee
and 
\[
N^{1/t}\le C\|w_N\|_{L^t(S)}
\le C\|w_N\|_{\dot B^s_{p,r}(\Omega)}
\le C N^{1/r}.
\]
We let $N\to\infty$ to deduce $r\leq t=1/\lambda$. The proof is finished.
\qed

\bigskip

\begin{cor}\label{corS_1}
  Let  $\Omega\subset \R^d$ be a bounded Lipschitz set and $S\subset \Omega$ be a measurable set with positive measure. Let 
  \be\label{eqcorS_1_1} 
  0<q, \tau\le \infty,  \quad 1\le p, r\le \infty, \quad 0<s<1, \quad 0\le a<1,
  \ee
  satisfy
  \be\label{eqcorS_1_2}
     \frac{1}{\tau}\ge  a\left(\frac{1}{p}-\frac{s}{d} \right)+\frac{1-a}{q}.
  \ee
If the equality holds in (\ref{eqcorS_1_2}), $q=\tau<\infty$, and $0<a<1$,   in addition  assume $r\le \tau$. 
We denote $m:=\min\{1, \tau, q\}$. Then, except the case 
\begin{equation}\label{Cor:3.1:critical}
q = \tau = \infty, \, a > 0, \  s = \frac{d}{p},\ \text{ and }  r>1,    
\end{equation}
there exists a constant $C>0$, depending only on $\tau, p, q, r, a, s, S,$ and $\Omega$, such that for every nonnegative $u\in B^s_{p, r}(\Omega)\cap L^q(\Omega)$, 
\be\label{eqcorS_1_0}
  \lVert u-(\avint_{S}|u|^m)^{\frac{1}{m}} \rVert_{L^{\tau} (\Omega)}\le C \lVert u \rVert_{\dot{B}_{p,r}^{s} (\Omega)}^{a} \lVert u \rVert_{L^{q}(\Omega)}^{1-a}. 
\ee
\end{cor}

The exceptional case \eqref{Cor:3.1:critical} follows from the exceptional case \eqref{Prop:2.1:except} since the proof of Corollary~\ref{corS_1} requires its application. In the case of \eqref{Prop:2.1:except}, $q = \tau = \infty, a > 0$ automatically forced $s = \frac{d}{p}$ from \eqref{eqS_2_2}. In the current case \eqref{Cor:3.1:critical}, ``$s = \frac{d}{p}$'' is explicitly stated because \eqref{eqcorS_1_2} only has $\frac{1}{\tau}\ge  a\left(\frac{1}{p}-\frac{s}{d} \right)+\frac{1-a}{q}$ and thus merely $q = \tau = \infty, a > 0$ does not imply $s = \frac{d}{p}$. 

\begin{proof}[Proof of Corollary~\ref{corS_1}]
  Let $C>0$ denote a constant depending only on $\tau, p, q, r, a, s$ and $\Omega$, which may vary from line to line. Let 
\[
  v=u-(\avint_{S}|u|^m)^{\frac{1}{m}}.
\]
We first show that 
\be\label{eqcorS_1_1:New} 
  \|v\|_{L^{\tau} (\Omega)}\lesssim \|v\|_{B^s_{p, r}(\Omega)}^a\|v\|_{L^q(\Omega)}^{1-a}.
\ee
If $a=0$, then by (\ref{eqcorS_1_2}), we have $\tau\le q$ and (\ref{eqcorS_1_1:New}) follows from H\"{o}lder's inequality. Below we assume $0<a<1$. 

\noindent 1. 
By Lemma \ref{lemD_E}, there exists an extension operator $E:B^s_{p, r}(\Omega)\cap L^q(\Omega)\to B^s_{p, r}(\R^d)\cap L^q(\R^d)$, such that 
\be\label{eqcorC_1_0}
  \|Ev\|_{B^s_{p,r}(\mathbb{R}^d)}
    \lesssim \|v\|_{B^s_{p,r}(\Omega)},\quad 
    \|Ev\|_{L^q(\mathbb{R}^d)}
    \lesssim \|v\|_{L^q(\Omega)}.
\ee

\noindent Case 1. $\frac{1}{\tau}=  a(\frac{1}{p}-\frac{s}{d})+\frac{1-a}{q}$. 
  
 In this case, by assumption, the parameters $\tau, p, q, r, s, a$ satisfies the assumptions in Proposition \ref{Prop:GN}. By Proposition \ref{Prop:GN}  and (\ref{eqcorC_1_0}), we have 
 \[
     \|v\|_{L^{\tau} (\Omega)}\le \|Ev\|_{L^{\tau} (\R^d)}\lesssim \|Ev\|_{\dot{B}^s_{p, r}(\R^d)}^a\|Ev\|_{L^q(\R^d)}^{1-a}\lesssim \|v\|_{B^s_{p, r}(\Omega)}^a\|v\|_{L^q(\Omega)}^{1-a}.
 \]
Thus, \eqref{eqcorS_1_1:New} was shown in this case. 
 
\noindent Case 2. $\frac{1}{\tau}>a(\frac{1}{p}-\frac{s}{d})+\frac{1-a}{q}$, and $0<q<\tau$.  

Since $a/p+(1-a)/q>0$ and $a(\frac{1}{p}-\frac{s}{d})+\frac{1-a}{q}<1/\tau$, 
there exists  $0<s'\le s$ such that 
\begin{equation}\label{Pf:Cor:3.1:def:tau'}
0\le \frac{1}{\tau'}:=a \left(\frac{1}{p}-\frac{s'}{d} \right)+\frac{1-a}{q}\le \frac{1}{\tau}.
\end{equation}
Then $0<q<\tau\le \tau'$.  
By Case 1 with $\tau, s$ replaced by $\tau', s'$, we have 
\begin{equation}\label{Pf:Cor:3.1:bd:L:tau'}
 \|v\|_{L^{\tau'}(\Omega)} \lesssim \|v\|_{B^{s'}_{p, r}(\Omega)}^a\|v\|_{L^q(\Omega)}^{1-a} 
\end{equation} 
On the other hand, since $s'\le s$, we have 
\begin{equation}\label{B:p:r:s:bigger:s}
\|v\|_{B^{s'}_{p, r}(\Omega)}\lesssim \|v\|_{B^{s}_{p, r}(\Omega)}.     
\end{equation}
Recall that $m=\min\{1, \tau, q\}$. It follows that
\[
   \|v\|_{L^{\tau} (\Omega)}\lesssim \|v\|_{L^{\tau'} (\Omega)} \overset{\eqref{Pf:Cor:3.1:bd:L:tau'}}{\lesssim} \|v\|_{B^{s'}_{p, r}(\Omega)}^a\|v\|_{L^q(\Omega)}^{1-a} \overset{\eqref{B:p:r:s:bigger:s}}{\lesssim} \|v\|_{B^s_{p, r}(\Omega)}^a\|v\|_{L^q(\Omega)}^{1-a}.
\]
So (\ref{eqcorS_1_1:New}) holds in Case 2.

\medskip
%
%

\noindent Case 3.
 $\frac{1}{\tau}>a(\frac{1}{p}-\frac{s}{d})+\frac{1-a}{q}$ and $q\ge \tau>0$. 

In this case,  there exists $0<t\le \tau$, such that 
\begin{equation}\label{Case:3:a}
\frac{1}{\tau}=\frac{a}{t}+\frac{1-a}{q}.    
\end{equation}
Then $1/t>1/p-s/d$, i.e. $s > d (1/p-1/t)$. So, the hypothesis (i) of Lemma~\ref{lemS_1} holds. 

If $t\ge 1$, by Lemma~\ref{lemS_1}, we have 
\begin{equation}\label{Case:t:ge:1}
\|v\|_{L^{t}(\Omega)}\lesssim \|v\|_{B_{p, r}^{s}(\Omega)}.
\end{equation} 
If $t<1$, then $1/t>1>1/p-s/d$ which implies $s >d (1/p-1)$. By Lemma~\ref{lemS_1} and the fact that $p\ge 1$, we have 
\begin{equation}\label{Case:t:strict:leq:1}
\|v\|_{L^{t}(\Omega)}\lesssim \|v\|_{L^{1}(\Omega)}\lesssim \|v\|_{L^{p}(\Omega)}\lesssim \|v\|_{B_{p, r}^{s}(\Omega)}.
\end{equation} 
By interpolation's inequality, \eqref{Case:t:ge:1} and \eqref{Case:t:strict:leq:1}, we have  
\[
   \|v\|_{L^{\tau}(\Omega)}\lesssim \|v\|_{L^{t}(\Omega)}^a\|v\|_{L^{q}(\Omega)}^{1-a} 
   \lesssim \|v\|_{B_{p, r}^{s}(\Omega)}^a\|v\|_{L^{q}(\Omega)}^{1-a}.
\]
So we have proved (\ref{eqcorS_1_1:New}) all cases.

Finally,  by Theorem~\ref{thmBP} with $\lambda=1/m\ge 1$,  and H$\ddot{\mathrm{o}}$lder's inequality, using the fact that $m=\min\{1, \tau, q\}$, we have 
\[
\begin{split}
   \|v\|_{L^{\tau}(\Omega)}  \overset{\eqref{eqcorS_1_1:New}}{\lesssim} \|v\|_{B_{p, r}^{s}(\Omega)}^a\|v\|_{L^{q}(\Omega)}^{1-a} \overset{\eqref{Def:norm:B:p:r:s:Omega}}{\approx} (\|v\|_{L^p(\Omega)}+\|u\|_{\dot{B}_{p, r}^{s}(\Omega)})^a\|v\|_{L^{q}(\Omega)}^{1-a} \lesssim \|u\|_{\dot{B}_{p, r}^{s}(\Omega)}^a\|u\|_{L^{q}(\Omega)}^{1-a}.
   \end{split}
\] 
\end{proof}

%
%

\section{Proof of Theorem~\ref{thm1_1}}\label{sec_4}
\subsection{Proof of necessity} 
We prove Theorem \ref{thm1_1}(b). Assume (\ref{eqCF}) holds for any $u\in C_c^{\infty}(\R^d)$ when $1/\tau+\gamma/d>0$ or for any $u\in C_c^{\infty}(\R^d\setminus\{0\})$ when $1/\tau+\gamma/d<0$. We show (\ref{eqC_3})-(\ref{eqC_5}) holds.  

\medskip

\noindent 1. Necessity of (\ref{eqC_3}). Let $0\ne u\in C^{\infty}_c(\mathring{K}\setminus\{0\})$, and set $u_{\lambda}(x):=u(\lambda x)$, $\lambda>0$. 
By computation, in view of \eqref{Weighted:Besov:bdd:dom}, we have 
\[
\begin{split}
   & \lVert |x|^{\gamma}u_{\lambda} \rVert_{L^{\tau}(K)}=\lambda^{-d/\tau-\gamma} \lVert |x|^{\gamma}u \rVert_{L^{\tau}(K)}, \\
   &  \lVert |x|^{\beta}u_{\lambda} \rVert_{L^{q}(K)}=\lambda^{-d/q-\beta} \lVert |x|^{\beta}u \rVert_{L^{q}(K)},\\
   & \lVert u_{\lambda} \rVert_{\dot{B}_{p,r}^{s,\alpha_1,\alpha_2} (K)}=\lambda^{s-d/p-\alpha} \lVert u \rVert_{\dot{B}_{p,r}^{s,\alpha_1,\alpha_2} (K)}.
   \end{split}
\]
By (\ref{eqCF}) for $u_{\lambda}$, we have
\[
  \lambda^{-d/\tau-\gamma} \lVert |x|^{\gamma}u \rVert_{L^{\tau} (K)}\le C
  \lambda^{a(s-\frac{d}{p}-\alpha)+(1-a)(-d/q-\beta)} \lVert u \rVert_{\dot{B}_{p,r}^{s,\alpha_1,\alpha_2} (K)}^{a}\lVert |x|^{\beta}u \rVert_{L^{q}(K)}^{1-a}. 
\]
Since $\lambda>0$ is arbitrary, we have (\ref{eqC_3}). 

\medskip
 
\noindent 2. Necessity of (\ref{eqC_4}). 

Let $x_0\in\mathring K$ be a unit vector, and  $\varphi\in C_c^{\infty}(B_1(0))$ be a nonzero function. For $R>0$, set $x_R :=Rx_0$ and $u_R :=\varphi(x-x_R)$. Since $K$ is a cone, we have $\supp u_R\subset B_1(x_R)\subset \mathring{K}$ for sufficiently large $R$. Let $C>0$ be a constant independent of $R$, which may vary from line to line. By computation, 
\be\label{eqC_4_1}
  \||x|^{\gamma}u_R\|_{L^{\tau}(K)}\ge C^{-1}R^{\gamma}, \quad \||x|^{\beta}u_R\|_{L^q(K)}\le CR^{\beta}.
\ee
To estimate $\|u_R\|_{\dot{B}^s_{p, r}(K)}$ defined by \eqref{Weighted:Besov:bdd:dom}, set 
\[
  w(x, y) :=|x|^{\alpha_1}|x+y|^{\alpha_2}|u_R(x+y)-u_R(x)|, \quad I(y):=\int_{K_y}|w(x, y)|^pdx. 
\]
Note that $u_R(x+y)-u_R(x)\ne 0$ only if $x\in B_1(x_R)$ or $x+y\in B_1(x_R)$. Let $R>8$. 
For $|y|\le 2$, in either case, we have $R/2\le |x|, |x+y|\le 2R$. Thus 
\[
  w(x, y)\le CR^{\alpha}|u_R(x+y)-u_R(x)|\le CR^{\alpha}|y|.
\]
So
\be\label{eqC_4_2}
  I(y)\le CR^{\alpha p}|y|^p, \quad |y|\le 2.
\ee
For $|y|\ge 2$, we have 
\[
  w(x, y)\le C|x|^{\alpha_1}|x+y|^{\alpha_2}.
\]
For $|y|>2R$, if $x\in B_1(x_R)$, then  $|y|/4\le |x+y|\le 2|y|$. We have $w(x, y)\le CR^{\alpha_1}|y|^{\alpha_2}$. If $x+y\in B_1(x_R)$, then $|y|/4\le |x|\le 2|y|$. Thus,
\begin{align}
I(y)\le& C\Bigg(\int_{K_y\cap B_1(x_R)}R^{\alpha_1 p}|y|^{\alpha_2 p}dx \nonumber \\
& \qquad \qquad +\int_{K_y\cap B_1(x_R-y)}R^{\alpha_2 p}|y|^{\alpha_1 p}dx \Bigg)\le C(R^{\alpha_1 p}|y|^{\alpha_2 p}+R^{\alpha_2 p}|y|^{\alpha_1 p}). \label{eqC_4_3}
\end{align}
For $2\le |y|\le R/2$, if either $x\in B_1(x_R)$ or $x+y\in B_1(x_R)$, we have $R/4\le |x|, |x+y|\le 2R$. 
Thus, $w(x,y)\le CR^{\alpha}$ and 
\be\label{eqC_4_4}
  I(y)\le CR^{\alpha p}.
\ee
For $R/2\le |y|\le 2R$, by (\ref{eqC_a}), we have $\alpha_ip>-d$, $i=1, 2$. Thus,
\[
\begin{split}
  I(y) & \le \int_{K_y\cap B_1(x_R)}R^{\alpha_1p}|x+y|^{\alpha_2 p}dx+\int_{K_y\cap B_1(x_R-y)}R^{\alpha_2p}|x|^{\alpha_1 p}dx\\
  & \le C(R^{\alpha_1 p}\int_{B_{1}(x_R+y)}|z|^{\alpha_2 p}dz+R^{\alpha_2p}\int_{B_{1}(x_R-y)}|z|^{\alpha_1 p}dz)\\
  & \le C(R^{\alpha_1 p}(1+|x_R+y|)^{\alpha_2p}+R^{\alpha_2 p}(1+|x_R-y|)^{\alpha_1p}).
  \end{split}
\]
Consequently, 
\begin{align*}
J:=&\int_{R/2<|y|\leq2R}
|y|^{-sr-d}I(y)^{r/p}\,dy \\ 
\leq& CR^{-sr-d}
\left(
R^{\alpha_1r}\int_{B_{3R}(0)}(1+|z|)^{\alpha_2r}\,dz
+R^{\alpha_2r}\int_{B_{3R}(0)}(1+|z|)^{\alpha_1r}\,dz
\right).
\end{align*}
By (\ref{eqC_a}) and (\ref{eqC_7}), we have $\alpha_i>-d/p\ge -s-d/r$, $i=1, 2$. So $\alpha_ir+d+sr>0$, and  
\[
   \int_{B_{3R}(0)}(1+|z|)^{\alpha_ir}\le CR^{\alpha_ir+d+sr}.
\] 
Then we have
\[
  J\le CR^{\alpha r}.
\]
By this, (\ref{eqC_4_2})-(\ref{eqC_4_4}), and (\ref{eqC_a}), we have 
\[
\begin{split}
   \lVert u_{R} \rVert_{\dot{B}_{p,r}^{s,\alpha_1,\alpha_2}(K)}^r &  =\int_{\R^d}|y|^{-sr-d}|I(y)|^{\frac{r}{p}} dy\\
  & \le C\Bigg(R^{\alpha r}\int_{ \{|y|<2 \}}|y|^{(1-s)r-d}  dy
   +R^{\alpha r}\int_{ \{2\le |y|\le R/2 \}}|y|^{-sr-d} dy+J\\
   & \quad +\int_{ \{|y|\ge 2R \}}(R^{\alpha_1r}|y|^{(\alpha_2-s)r-d}+R^{\alpha_2r}|y|^{(\alpha_1-s)r-d})dy \Bigg)  \le CR^{\alpha r}. 
  \end{split}
\]
By this, (\ref{eqC_4_1}), and (\ref{eqCF}), we have 
\[
  R^{\gamma}\le CR^{a\alpha+(1-a)\beta}.
\]
Letting $R\to \infty$ gives us $\gamma\le a\alpha+(1-a)\beta$; thus,  (\ref{eqC_4}) holds.

\medskip

\noindent 3. Necessity of (\ref{eqC_5}).

We first consider the case $0<a<1$ and assume 
\begin{equation}\label{Def:D}
D:=\frac d\tau+\gamma =\frac dp+\alpha-s = \frac dq+\beta\ne 0.
\end{equation} 
We prove 
\be\label{eqNC_C}
  \frac{1}{\tau}\le \frac{a}{r}+\frac{1-a}{q}.
\ee 
Let $\epsilon \in (0, \frac{1-s}{2})$ and $\eta\in C^{\infty}_c(B_2(0))$ be a smooth cut-off function satisfying $0\le \eta\le 1$, $\eta=1$ on $B(0,1)$. Below we let $C>0$ denote a constant depending only on $p, q, \tau, s, r, a, \gamma, \alpha, \beta, d$, which may vary from line to line.
We set 
\begin{equation}\label{Def:u:eps}
u_{\epsilon}( x ):=\eta(x)|x|^{-D+\epsilon}.
\end{equation} 
By computation 
  \begin{equation}\label{eqNC_1}
         \int_{K}||x|^{\gamma}u_{\epsilon}|^{\tau} dx  
                           \ge \frac{1}{C}\int_{0}^{1}\rho^{\epsilon \tau-1}d\rho
           \ge \frac{1}{C}\epsilon^{-1}. 
    \end{equation}
\begin{equation}\label{eqNC_2}
 \int_{K}||x|^{\beta}u_{\epsilon}|^{q} dx  
                           \le C\int_{0}^{2}\rho^{\epsilon q-1}d\rho
           \le C\epsilon^{-1}.
\end{equation} 
To estimate $\|u_\epsilon\|_{\dot{B}^s_{p, r}(K)}$ defined by \eqref{Weighted:Besov:bdd:dom}, set 
\begin{equation}\label{Def:I(y)}
I(y) :=\int_{K_y}|x|^{\alpha_1 p}|x+y|^{\alpha_2 p}|u_{\epsilon}(x+y)-u_{\epsilon}(x)|^pdx.
\end{equation}     
    \noindent\textbf{Case 1.} $|y|<\frac{1}{4}$. 
    Note that
    \[
       u_{\epsilon}(x+y)-u_{\epsilon}(x)=\eta(x+y)
\left(|x+y|^{-D+\varepsilon}-|x|^{-D+\varepsilon}\right)+\left(\eta(x+y)-\eta(x)\right)|x|^{-D+\varepsilon}.
    \]
   Since $0\le \eta\le 1$, we have  
\begin{equation*}
|I(y)|  \leq I_{1} + I_{2} 
\end{equation*}     
where 
\begin{subequations}\label{Def:I1:I2}
\begin{align}
I_{1} : =& C\int_{K_y}|x|^{\alpha_1 p}|x+y|^{\alpha_2 p} \left\lvert |x+y|^{-D+\varepsilon}-|x|^{-D+\varepsilon} \right\rvert ^p dx, \\
I_{2} :=&  C\int_{K_y}|x|^{\alpha_1 p}|x+y|^{\alpha_2 p} \left\lvert |\eta(x+y)-\eta(x)||x|^{-D+\varepsilon} \right\rvert^p dx. 
\end{align}
\end{subequations} 
Denote $\rho :=|y|$ and write $y :=\rho\theta$ with $|\theta|=1$. Set 
\[
  w(z, \theta)= |z|^{p\alpha_1}|z+\theta|^{p\alpha_2}||z+\theta|^{-D+\epsilon}-|z|^{-D+\epsilon}|^p.
\]  
Making the change of variables $x=\rho z$. By computation, using  \eqref{Def:D}, we have
\[
I_1 \le C\rho^{p(\alpha-D+\epsilon)+d}\int_{\R^d}w(z, \theta)dz\le C\rho^{p(s+\epsilon)}(J_1+J_2+J_3) 
\]
where 
\[
  J_1:=\int_{ \{|z|<1/2 \}}w(z, \theta)dz, \quad J_{2} := \int_{ \{1/2<|z|<2 \}}w(z, \theta)dz, \quad J_{3} := \int_{ \{|z|>2 \}}w(z, \theta)dz. 
\]
By \eqref{Def:D}, we have
\begin{equation}\label{Rewrite:D}
\alpha_1-D+\epsilon=s-\frac{d}{p}-\alpha_2+\epsilon, \qquad \alpha_{2}-D+\epsilon=s-\frac{d}{p}-\alpha_{1}+\epsilon.
\end{equation}  
Since $\alpha_ip+d>0$ and $\alpha_i<s$ for $i=1, 2$, by the above we have
\[
      |J_1|\le C\int_{\{|z|<1/2\}}(|z|^{p\alpha_1}+|z|^{p(\alpha_1-D+\epsilon)})dz\le C\int_0^{1/2}(\rho^{\alpha_1 p+d-1}+\rho^{p(s-\alpha_2+\epsilon)-1})d\rho\le C,
    \]
    \[
      |J_2|\le C\int_{\{1/2<|z|<2\}}(|z+\theta|^{p\alpha_2}+|z+\theta|^{p(\alpha_2-D+\epsilon)})dz\le C\int_0^{3}(\rho^{\alpha_2 p+d-1}+\rho^{p(s-\alpha_1+\epsilon)-1})d\rho\le C.
    \]
For $|z|>2$, we have $||z+\theta|^{-D+\epsilon}-|z|^{-D+\epsilon}|\le C|z|^{-D-1+\epsilon}|\theta|$. Since $0<\epsilon <(1-s)/2$, we have  
\[
\begin{split}
|J_3| & \le C\int_{\{|z|>2\}}|z|^{(\alpha-D-1+\epsilon)p}dz%
\le C\int_2^{\infty}\rho^{(s-1+\epsilon)p-1}\le C.
\end{split}
\]
So 
    \[
      |I_1|  \le C\rho^{p(s+\epsilon)}(J_1+J_2+J_3)\le C\rho^{p(s+\epsilon)}. 
    \]
    Next, for $|y|<\frac{1}{4}$, $\eta(x+y)-\eta(x)= 0$ if $|x|<\frac{3}{4}$ or $|x|>\frac{9}{4}$. 
Thus, 
\[
\begin{split}
 I_2 
 & \le C\int_{\{\frac{3}{4}\le |x|\le \frac{9}{4}, \frac{1}{2}\le |x+y|\le \frac{5}{2}\}} |x|^{\alpha_1 p}|x+y|^{\alpha_2 p}|\eta(x+y)-\eta(x)|^p|x|^{(-D+\varepsilon)p}
 \le C|y|^p\le C|y|^{p(s+\epsilon)}
 \end{split}
 \]
 where we used the fact that $0<s< 1-\epsilon$.  

Combining the estimates of $I_1, I_2$,  we have 
   \be\label{eqNC_3}
     |I(y)|\le C|y|^{p(s+\epsilon)}, \quad |y|<\frac{1}{4}.
        \ee

\noindent \textbf{Case 2}. $|y|\ge \frac{1}{4}$. 
We first consider the case $|y|>4$. Then either $\eta(x)=0$ or $\eta(x+y)=0$.
 
If $\eta(x)\ne 0$, then 
\begin{equation*}
|y|/2\le |y|-|x|\le |x+y|<|x|+|y|<2+|y|\le 2|y|.     
\end{equation*}
If $\eta(x+y)\ne 0$, then 
\begin{equation*}
|y|/2\le |y|-|x+y|\le |x|\le |x+y|+|y| \le 2|y|.     
\end{equation*}
     By (\ref{Rewrite:D}) and the fact that $\alpha_1, \alpha_2<s$, we have 
    \be\label{eqNC_4}
      \begin{split}
        |I(y)| 
        & \le C\left(\int_{K\cap \{|x|<2\}}|x|^{p(\alpha_1-D+\epsilon)}|y|^{p\alpha_2}+\int_{K\cap \{|x+y|<2\}}|x+y|^{p(\alpha_2-D+\epsilon)}|y|^{\alpha_1p}\right)\\
        & \le  C(|y|^{\alpha_1p}+|y|^{\alpha_2p}).
      \end{split}
    \ee
    If $1/4\le |y|\le 4$,  by (\ref{Def:I(y)}), we have  
      \be\label{eqNC_5}
      \begin{split}
        |I(y)| 
        & \le C\left(\int_{\{|x|<2\}}|x|^{p(\alpha_1-D+\epsilon)}|x+y|^{p\alpha_2}+\int_{\{|x+y|<2\}}|x+y|^{p(\alpha_2-D+\epsilon)}|x|^{p\alpha_1} \right)\\
        & =:C(I_1+I_2).
      \end{split}
    \ee
   For $|x|<1/16$, we have $|x+y|\ge |y|-|x|\ge 3/16$. So, 
    \[
      \begin{split}
        I_1\le& \left(\int_{\{|x|<1/16\}}+\int_{\{1/16\le |x|\le 2\}}\right)|x|^{p(\alpha_1-D+\epsilon)}|x+y|^{p\alpha_2}\\
        & \le C \left(\int_{\{|x|<1/16\}}|x|^{p(\alpha_1-D+\epsilon)}+\int_{\{1/16\le |x|\le 2 \}}|x+y|^{p\alpha_2} \right)\le C.
      \end{split}
    \]
Similarly, $I_2\le C$. Thus we have $I\le C$. 
By (\ref{eqNC_3}), (\ref{eqNC_4}) and (\ref{eqNC_5}), we have 
    \[
    \begin{split}
      \lVert u_{\epsilon} \rVert_{\dot{B}_{p,r}^{s,\alpha_1,\alpha_2}(K)}  =&\left(\int_{\R^d}|y|^{-sr-d}I(y)^{\frac{r}{p}}dy\right)^{\frac{1}{r}}\\
      & \leq C\Bigg(\int_{ \{|y|\le 1/4\}}|y|^{\epsilon r-d}dy+\int_{\{1/4\le |y|\le 4\}}dy \\
      & \qquad +\int_{\{|y|>4\}}(|y|^{-(s-\alpha_1)r-d}+|y|^{-(s-\alpha_2)r-d})dy \Bigg)^{\frac{1}{r}}\le C\epsilon^{-\frac{1}{r}}.
      \end{split}
    \]
Now we apply (\ref{eqCF}) to  $u_{\epsilon}$ through its smooth approximation. For each $n\in\mathbb{N}$, let $F_n\in C^{\infty}([0, \infty))$ satisfy 
\[
F_n=0\textrm{ on } \left[0, \frac{1}{n}\right],\quad F_n=const\textrm{ on }[n, \infty), \quad 0\leq F_n'\leq1,\quad
F_n(t)\to t\quad\text{as }n\to\infty. 
\]
  Set \(u_{\epsilon,n}:=F_n(u_\epsilon)\). Then \(u_{\epsilon,n}\in C_c^\infty(\mathbb R^d)\). Particularly, if \(D<0\), then $u_{\epsilon,n}$ vanishes near the origin. Moreover, we have
\[
0\leq u_{\epsilon,n}\leq u_\epsilon,\qquad
|u_{\epsilon,n}(x+y)-u_{\epsilon,n}(x)|
\leq|u_\epsilon(x+y)-u_\epsilon(x)|.
\]
Consequently,
\[
\||x|^\beta u_{\epsilon,n}\|_{L^q(K)}
\leq\||x|^\beta u_\epsilon\|_{L^q(K)},\qquad
\|u_{\epsilon,n}\|_{\dot B^{s,\alpha_1,\alpha_2}_{p,r}(K)}
\leq\|u_\epsilon\|_{\dot B^{s,\alpha_1,\alpha_2}_{p,r}(K)}.
\]
Applying (\ref{eqCF}) to \(u_{\epsilon,n}\) and letting \(n\to\infty\), we obtain (\ref{eqCF}) for \(u_\epsilon\) by Fatou's lemma.

By this, (\ref{eqNC_1}), and (\ref{eqNC_2}), using (\ref{eqCF}) for $u_{\epsilon}$, we have 
    \[
      \epsilon^{-1/\tau}\le C\epsilon^{-\frac{a}{r}-\frac{1-a}{q}}.
    \]   
    So (\ref{eqC_5}) holds when  $1/p+(\alpha-s)/d=1/q+\beta/d=1/\tau+\gamma/d$.

  Now we turn to $a=0$ or $a=1$.  In view of (\ref{eqC_3}),   when $a=0$,  we have $1/\tau+\gamma/d=1/q+\beta/d$, and when $a=1$, we have  $1/\tau+\gamma/d=1/p+(\alpha-s)/d$. The inequality in (\ref{eqC_5}) follows from the same proof as above. 
  \qed

\bigskip

\subsection{Proof of sufficiency} 
We first study (\ref{eqCF}) under the condition  \eqref{eqB_1_0}, i.e. 
\begin{equation*}
\frac{1}{\tau}\le \frac{a}{r}+\frac{1-a}{q}.  \end{equation*}

We will use the following results. 
\begin{lem}\label{Lem:3.4}
Let $\Lambda > 1$ and $\tau \ge 1$. There exists a constant $C>0$, depending only on $\Lambda$ and $\tau$, such that  
\begin{equation*}
( \lvert a \rvert + \lvert b \rvert)^{\tau} \leq c \lvert a \rvert^{\tau} + \frac{C}{(c-1)^{\tau -1}} \lvert b \rvert^{\tau}, \qquad \forall \, a, b \in \mathbb{R}, \quad c\in (1, \Lambda).
\end{equation*}
\end{lem}
The proof of Lemma~\ref{Lem:3.4} in case $\tau>1$ follows from \cite[Lemma 3.2]{NS18}, and the case $\tau=1$ is immediate.


\begin{lem}\label{lem3_A}
Let $0<m\leq 1$ and let $(E,\mu)$ be a measure space
with $0<\mu(E)<\infty$. Then for any nonnegative
$u\in L^1(E)$ and any $c\geq 0$,
\begin{equation}\label{eq3_A_1}
\left|\left(\avint_E u^m\,d\mu\right)^{1/m}-c\right|
\leq \frac1m\avint_E|u-c|\,d\mu.
\end{equation}
\end{lem}
\begin{proof}[Proof of Lemma~\ref{lem3_A}]
For convenience, set $A:=\left(\avint_E u^m\,d\mu\right)^{1/m}$.
If $A\geq c$, then since $0<m\le 1$, by H\"{o}lder's inequality we have 
\[
|A-c|=A-c
\leq \avint_E u\,d\mu-c
\leq \avint_E|u-c|\,d\mu\le \frac{1}{m}\avint_E|u-c|\,d\mu.
\]
Thus, \eqref{eq3_A_1} holds.

Next, suppose that $A<c$. Particularly, $c>0$.
By the concavity of $x\mapsto x^m$ on $[0,\infty)$, we have
\begin{equation}\label{eq3_A_2}
mc^{m-1}(c-A)
\leq c^m-A^m
=\avint_E(c^m-u^m)\,d\mu.
\end{equation}
We claim that
\begin{equation}\label{eq3_A_3}
c^m-a^m\leq c^{m-1}|c-a|,
\qquad \forall\,a\geq 0.
\end{equation}
Indeed,  if $a\geq c$, then the above is obvious.
If $0\leq a<c$, then $(a/c)^m\geq a/c$, and hence
\[
c^m-a^m
=c^m\left(1-\left(\frac ac\right)^m\right)
\leq c^m\left(1-\frac ac\right)
=c^{m-1}|c-a|.
\]
Combining \eqref{eq3_A_2} and \eqref{eq3_A_3}, we obtain
\[
mc^{m-1}(c-A)
\leq c^{m-1}\avint_E|u-c|\,d\mu,
\]
which gives \eqref{eq3_A_1}.
\end{proof}
\begin{rmk}
  The constant $1/m$ in (\ref{eq3_A_1}) is optimal. Indeed, take $E=(0, 1)$, $c=1$. For $\epsilon>0$, let $u_{\epsilon} :=\chi_{(\epsilon, 1)}$. Then 
  \[
\frac{\left|\left(\avint_Eu_{\epsilon}^m\right)^{1/m}-1\right|}
{\avint_E|u_{\epsilon}-1|}
=\frac{1-(1-\epsilon)^{1/m}}{\epsilon}
\to \frac{1}{m}, \quad \textrm{ as }\epsilon\to 0.
\]
\end{rmk}

Let  $K=\mathbb{R}^d$ or $K$ be the cone given by (\ref{eq_cone}). Set
\begin{equation}\label{Def:Ak}
A_{k} := \{x\in \mathbb{R}^{d}: \, 2^{k} \leq \lvert x \rvert < 2^{k+1}\}\cap K, \quad k\in\Z.
\end{equation}

As a consequence of Lemma \ref{lem3_A}, we have the following inequality. 

\begin{cor}\label{cor3_A}
Let $0<m\le \sigma\le 1$, and assume $\lvert A_{k} \rvert > 0$. Then there exists a constant $C>0$, depending only on $d, \sigma$ and $m$, such that for every nonnegative $u\in L^1(A_{k}\cup A_{k+1})$, 
\begin{equation}\label{Lem:4.2:claim}
\left\lvert \left( \avint_{A_{k}} u^{m} \right)^{\frac{\sigma}{m}} - \left( \avint_{A_{k+1}} u^{m} \right)^{\frac{\sigma}{m}} \right\rvert \leq C \avint_{A_{k} \cup A_{k+1}} \lvert u - (\avint_{A_{k} \cup A_{k+1}} u^{m})^{\frac{1}{m}} \rvert^{\sigma}.    
\end{equation}
\end{cor}
\begin{proof}[Proof of Corollary~\ref{cor3_A}]
Let 
$
  c=\big( \avint_{A_{k} \cup A_{k+1}} u^{m} \big)^{\frac{1}{m}}.
$
By Lemma \ref{lem3_A} and the fact that $|A_{k+1}|=2^d|A_k|$, we have 
\be
\begin{split}
 &  \lvert \big( \avint_{A_{k}} u^{m} \big)^{\frac{\sigma}{m}} - \big( \avint_{A_{k+1}} u^{m} \big)^{\frac{\sigma}{m}} \rvert 
    \leq
   \lvert \big( \avint_{A_{k}} (u^{\sigma})^{\frac{m}{\sigma}} \big)^{\frac{\sigma}{m}} - c^{\sigma} \rvert  + \lvert \big( \avint_{A_{k+1}} (u^{\sigma})^{\frac{m}{\sigma}}  \big)^{\frac{\sigma}{m}} - c^{\sigma} \rvert  \\
& \le \frac{1}{m}\left(\avint_{A_k}|u^{\sigma}-c^{\sigma}|+\avint_{A_{k+1}}|u^{\sigma}-c^{\sigma}|\right)
\le  C \avint_{A_{k} \cup A_{k+1}} \lvert u - (\avint_{A_{k} \cup A_{k+1}} u^{m})^{\frac{1}{m}} \rvert^{\sigma}.
\end{split}
\ee
\end{proof}

 \begin{lem}\label{lemI_1}
   Let  $d\ge 1$, 
   $K=\mathbb{R}^d$ or $K$ be the cone given by (\ref{eq_cone}). Let       $\tau, p, q, r, s, a, \gamma, \alpha_1, \alpha_2, \beta$ satisfy  (\ref{eqC_1}), (\ref{eqC_3}), (\ref{eqC_4}), (\ref{eqB_1_0}), and $\frac{1}{\tau}+\frac{\gamma}{d}\ne 0$. 
     Then there exists a constant $C>0$, depending only on $\tau, p, q, r, s, a, \gamma, \alpha_1, \alpha_2,  \beta$, 
     and $K$,   such that 
       \begin{equation}\label{eqB_1_1}
      \||x|^{\gamma}u\|_{L^{\tau}(K)} \le  C\|u\|_{\dot{B}^{s,\alpha_1,\alpha_2}_{p, r}(K)}^a\||x|^{\beta}u\|_{L^q(K)}^{1-a}, 
  \end{equation}
  for all $u\in C_c^{0, 1}(\R^d)$ if $\frac{1}{\tau}+\frac{\gamma}{d}>0$, and all $u\in C_c^{0, 1}(\R^d\setminus\{0\})$ if $\frac{1}{\tau}+\frac{\gamma}{d}<0$. 
  \end{lem}
  \begin{proof}[Proof of Lemma~\ref{lemI_1}]
  Let $C>0$ denote a constant depending only on the fixed parameters, namely  $\tau, p, q, r, s, a, \gamma, \alpha_1, \alpha_2,  \beta, K$, which may vary from line to line. 
  Since $||u(x+y)|-|u(x)||\le |u(x+y)-u(x)|$, we may assume that $u\ge 0$. If $a=0$, then by (\ref{eqC_3}), (\ref{eqC_4}), (\ref{eqB_1_0}), we have $\tau=q$ and $\gamma=\beta$. So (\ref{eqB_1_1}) is immediate. Below we assume $0<a\le 1$.
   
  \medskip

  \noindent 1. Let $A_k$ be defined by (\ref{Def:Ak}) and denote $W_k:=A_{k-1}\cup A_{k} \cup A_{k+1}$. 
  
  \noindent\textbf{Claim}:
\be\label{eq4_1_C}
   \int_{K} \lvert x \rvert^{\gamma \tau}|u|^{\tau} dx \le CJ,
\ee
where 
\begin{equation}\label{Lem:4.3:Def:J}
J:= \sum_{k\in \Z}\left( 2^{k\alpha}\lVert u \rVert_{\dot{B}_{p,r}^{s}(W_k)} \right)^{a\tau} \left( 2^{k\beta q}\int_{W_k} \lvert u \rvert^{q} dx \right)^{\frac{(1-a)\tau}{q}}. 
\end{equation}
\emph{Proof of Claim}:
Let $m:=\min\{1, \tau, q\}$. By (\ref{eqC_3}) and (\ref{eqC_4}), we have 
\[
 \frac{1}{\tau}\ge a(\frac{1}{p}-\frac{s}{d})+\frac{1-a}{q}.
\]
If $q=\tau$, then (\ref{eqB_1_0}) implies $r\le \tau$. For $0<a<1$, applying 
 Corollary \ref{corS_1} with $\Omega=S=\operatorname{int}(A_0)$, there exists a constant $C > 0$ such that 
   \[
   \begin{split}
     \int_{A_0}|x|^{\gamma\tau}\big|u-(\avint_{A_0}u^m)^{\frac{1}{m}}\big|^{\tau} dx& \le C  \int_{A_0}\big|u-(\avint_{A_0}u^m)^{\frac{1}{m}}\big|^{\tau} dx\le C\|u\|_{\dot{B}^s_{p, r}(A_0)}^{a\tau}\|u\|_{L^q(A_0)}^{(1-a)\tau}. 
     \end{split}
   \]
   If $a=1$, then since $1/p-s/d\le 1/\tau\le 1/r$, by Theorem \ref{thmBP} with $\lambda=1/m$ and Lemma \ref{lemS_1}, the above also holds. 
   By scaling and (\ref{eqC_3}), we have 
   \[
      \int_{A_k}|x|^{\gamma\tau}\big|u-(\avint_{A_k}u^m)^{\frac{1}{m}}\big|^{\tau} dx \le C2^{k\tau(a\alpha+(1-a)\beta)}\|u\|_{\dot{B}^s_{p, r}(A_k)}^{a\tau}\|u\|_{L^q(A_k)}^{(1-a)\tau}.
   \]
   This implies 
   \begin{equation}\label{Pf:Thm:2.1:y}
\int_{A_{k}} \lvert x \rvert^{\gamma \tau} \lvert u \rvert^{\tau} dx  \le  C2^{k(\gamma \tau + d)} \left\lvert (\avint_{A_{k}} u^{m})^{\frac{1}{m}} \right\rvert^{\tau} + C\lVert u \rVert_{\dot{B}_{p,r}^{s,\alpha_1,\alpha_2}(A_{k})}^{a\tau} \lVert \lvert x \rvert^{\beta} u \rVert_{L^{q}(A_{k})}^{(1-a) \tau}.
\end{equation}
Summing the above over $k\in \Z$, using that $A_k\subset W_k$ and $|x|\sim 2^k$ in $A_k$, we have 
\be\label{eq4_1_1}
   \int_{K} \lvert x \rvert^{\gamma \tau} \lvert u \rvert^{\tau} dx  \le C\sum_{k\in\Z} 2^{k(\gamma \tau + d)} \left\lvert (\avint_{A_{k}} u^{m})^{\frac{1}{m}} \right\rvert^{\tau}  +CJ. 
\ee
Denote 
\[
   I:= \sum_{k\in\Z} 2^{k(\gamma \tau + d)} \left\lvert (\avint_{A_{k}} u^{m})^{\frac{1}{m}} \right\rvert^{\tau}.
\]
Let $\sigma :=\min\{1, \tau\}$. Then $0<m\le \sigma\le 1$. By (\ref{eqC_3}) and (\ref{eqC_4}), we have 
\[
  \frac{1}{\sigma}\ge \frac{1}{\tau}\ge a(\frac{1}{p}-\frac{s}{d})+\frac{1-a}{q}.
\]
Note $m=\min\{1, \sigma, q\}$. By similar arguments as above, applying Corollary \ref{corS_1} with $\Omega=S=\operatorname{int}(A_0\cup A_1)$, with $\tau$ replaced by $\sigma$ when $0<a<1$, and Theorem \ref{thmBP} and Lemma \ref{lemS_1} when $a=1$,  we have 
\begin{equation*}
\left\lVert u-(\avint_{A_{0} \cup A_{1}} u^{m})^{\frac{1}{m}} \right\rVert_{L^{\sigma}(A_0\cup A_1)}\le C\|u\|_{\dot{B}^s_{p, r}(A_0\cup A_1)}^a\|u\|_{L^q(A_0\cup A_1)}^{1-a}.    
\end{equation*}
By Corollary \ref{cor3_A} and 
 similar scaling argument as the above, for any $k\in \Z$, we have 
 \begin{equation}\label{eq4_A_2}
\begin{split}
 & \lvert (\avint_{A_{k}} u^{m})^{\frac{\sigma}{m}} - (\avint_{A_{k+1}} u^{m})^{\frac{\sigma}{m}} \rvert\le C \avint_{A_{k} \cup A_{k+1}} \lvert u - (\avint_{A_{k} \cup A_{k+1}} u^{m})^{\frac{1}{m}} \rvert^{\sigma}\\
 & \le C \left( 2^{kd(\frac{s}{d} - \frac{1}{p} )} \lVert u \rVert_{\dot{B}_{p,r}^{s}(A_{k} \cup A_{k+1})} \right)^{a\sigma} \left( \avint_{A_{k} \cup A_{k+1}} \lvert u \rvert^{q} dx \right)^{\frac{(1-a)\sigma}{q}}=:B_k.
\end{split}
\end{equation}
Since $\tau/\sigma\ge 1$, by Lemma \ref{Lem:3.4} with $\tau$ replaced by $\tau/\sigma$, for any $0<\epsilon<1$, we have 
\be\label{eq4_A_1}
   \big(\avint_{A_{k}} u^{m}\big)^{\frac{\tau}{m}}\le \left((\avint_{A_{k+1}} u^{m})^{\frac{\sigma}{m}}+B_k\right)^{\frac{\tau}{\sigma}}
   \le (1+\epsilon)\big(\avint_{A_{k+1}} u^{m}\big)^{\frac{\tau}{m}}+C_{\epsilon}B_k^{\frac{\tau}{\sigma}}.
\ee

\medskip

\noindent Case 1. $\gamma\tau+d>0$. 
Multiply (\ref{eq4_A_1}) by $2^{k(\gamma\tau+d)}$. By (\ref{eqC_3}), we have 
\[
\begin{split}
& 2^{k(\gamma \tau + d)} \big(\avint_{A_{k}} u^{m}\big)^{\frac{\tau}{m}}
 \le (1+\epsilon)2^{k(\gamma \tau + d)}\big(\avint_{A_{k+1}} u^{m}\big)^{\frac{\tau}{m}}+C_{\epsilon}2^{k(\gamma \tau + d)}B_k^{\frac{\tau}{\sigma}}\\
& \le \frac{1+\epsilon}{2^{\gamma\tau+d}}2^{(k+1)(\gamma \tau + d)}\big(\avint_{A_{k+1}} u^{m}\big)^{\frac{\tau}{m}}+C_{\epsilon}\left( 2^{k\alpha} \lVert u \rVert_{\dot{B}_{p,r}^{s}(A_{k} \cup A_{k+1})} \right)^{a\tau} \left( 2^{k\beta q}\int_{A_{k} \cup A_{k+1}} \lvert u \rvert^{q} dx \right)^{\frac{(1-a)\tau}{q}}.
\end{split}
\]
Since $\gamma\tau+d>0$, fix $\epsilon$ sufficiently small such that  $\theta:=\frac{1+\epsilon}{2^{\gamma\tau+d}}<1$. Since $u\in C_c^{0, 1}(\R^d)$, we have $I<\infty$. Taking the sum of the above over $k\in \Z$, we have
\[
  I\le C\sum_{k\in \Z}\left( 2^{k\alpha} \lVert u \rVert_{\dot{B}_{p,r}^{s}(A_{k} \cup A_{k+1})} \right)^{a\tau} \left( 2^{k\beta q}\int_{A_{k} \cup A_{k+1}} \lvert u \rvert^{q} dx \right)^{\frac{(1-a)\tau}{q}}\le CJ. 
\]
By this and (\ref{eq4_1_1}), we have (\ref{eq4_1_C}).

\medskip

\noindent Case 2. $\gamma\tau+d<0$. By (\ref{eq4_A_2}) with $k$ replaced by $k-1$ and arguing as in (\ref{eq4_A_1}), we have 
\[
  (\avint_{A_{k}} u^{m})^{\frac{\tau}{m}}\le (1+\epsilon)(\avint_{A_{k-1}} u^{m})^{\frac{\tau}{m}}+C_{\epsilon}B_{k-1}^{\frac{\tau}{\sigma}}. 
\]
Multiplying the above by $2^{k(\gamma\tau+d)}$, using (\ref{eqC_3}), we have  
\[
\begin{split}
  2^{k(\gamma \tau + d)} (\avint_{A_{k}} u^{m})^{\frac{\tau}{m}} 
  & \le (1+\epsilon)2^{\gamma\tau+d}2^{(k-1)(\gamma \tau + d)}(\avint_{A_{k-1}} u^{m})^{\frac{\tau}{m}}\\
  & +C_{\epsilon}\left( 2^{k\alpha} \lVert u \rVert_{\dot{B}_{p,r}^{s}(A_{k} \cup A_{k-1})} \right)^{a\tau} \left( 2^{k\beta q}\int_{A_{k} \cup A_{k-1}} \lvert u \rvert^{q} dx \right)^{\frac{(1-a)\tau}{q}}.
  \end{split}
\]
Since $\gamma\tau+d<0$, we may fix $\epsilon$ sufficiently small such that $\theta:= (1+\epsilon)2^{\gamma\tau+d}<1$. Since $u\in C_c^{0, 1}(\R^d\setminus\{0\})$, we have $I<\infty$. Taking the sum of the above over $k\in \Z$, we also have $I\le CJ$. By this and (\ref{eq4_1_1}), we also have   (\ref{eq4_1_C}). The Claim is proved.

\medskip

\noindent 2. Next, we show
\be\label{eq4_A_J}
  J\le C\|u\|_{\dot{B}^{s,\alpha_1,\alpha_2}_{p, r}(K)}^{a\tau}\||x|^{\beta}u\|_{L^q(K)}^{(1-a)\tau}.
\ee
 We first recall the following facts. For $c, d\ge 0$, $c+d\ge 1$,  and sequences $x_n, y_n\ge 0$, $n\ge 1$, we have 
\begin{equation}\label{eqD_C_1}
   \sum_{n=1}^{\infty} x_n^cy_n^d\le \Big(\sum_{n=1}^{\infty} x_n\Big)^c\Big(\sum_{n=1}^{\infty} y_n\Big)^d. 
\end{equation}
For $c\ge 1$, we have
\be\label{eqD_C_2}
\sum_{n=1}^{\infty} x_n^c\le  \Big(\sum_{n=1}^{\infty} x_n\Big)^c.
\ee
Set  $M_k[u]:=\|u\|_{\dot{B}^{s,\alpha_1,\alpha_2}_{p, r}(W_{k})}^r$. 
Note $2^{k-1}\le |x|, |x+y|\le 2^{k+2}$ for $x\in (W_k)_y$, we have 
\begin{equation*}
C^{-1}M_{k}^{\frac{1}{r}}\le 2^{k\alpha} \lVert u \rVert_{\dot{B}_{p,r}^{s}(W_{k})}\le CM_{k}^{\frac{1}{r}}.    
\end{equation*}
By this, \eqref{Lem:4.3:Def:J}, 
\eqref{eqD_C_1}, and (\ref{eqB_1_0})
\be\label{eq4_1_3}
\begin{split}
J \le &  C\sum_{k\in \Z} M_{k}^{\frac{a\tau}{r}} \left(  \int_{W_{k}} \left\lvert \, \lvert x \rvert^{\beta} u \right\rvert^{q} dx \right)^{\frac{(1-a)\tau}{q}} \le C \left(\sum_{k\in \Z}M_k\right)^{\frac{a\tau}{r}} \left(\sum_{k\in\Z}\int_{W_k}||x|^{\beta}u|^q dx\right)^{\frac{(1-a)\tau}{q}} \\
& \le 
  C \left(\sum_{k\in \Z}M_k\right)^{\frac{a\tau}{r}} \||x|^{\beta}u\|_{L^q(K)}^{(1-a)\tau}. 
  \end{split} 
  \ee

Since $r\ge p$, by (\ref{eqD_C_2}), we have 
   \[
   \begin{split}
      \sum_{k\in\Z}M_{k}[u] & =\sum_{k\in\Z}\int_{\R^d}|y|^{-sr-d}\left(\int_{(W_k)_y}|x|^{\alpha_1p}|x+y|^{\alpha_2p}|u(x+y)-u(x)|^pdx\right)^{\frac{r}{p}}dy\\
      & \le \int_{\R^d}|y|^{-sr-d}\left(\sum_{k \in\Z}\int_{(W_k)_y}|x|^{\alpha_1p}|x+y|^{\alpha_2p}|u(x+y)-u(x)|^pdx\right)^{\frac{r}{p}}dy\\
      & \le 3^{\frac{r}{p}}\int_{\R^d}|y|^{-sr-d}\left(\int_{K_y}|x|^{\alpha_1p}|x+y|^{\alpha_2p}|u(x+y)-u(x)|^pdx\right)^{\frac{r}{p}}dy\\
      & =3^{\frac{r}{p}} \|u\|_{\dot{B}^{s,\alpha_1,\alpha_2}_{p, r}(K)}^r. 
      \end{split}
   \]
By this, (\ref{eq4_1_3}) and (\ref{eq4_1_C}), we have (\ref{eqB_1_1}). The proof is finished.    
\end{proof}

\noindent\emph{Proof of sufficiency of Theorem~\ref{thm1_1}}: 
Let $\tau, p, q, s, r, a, \gamma, \alpha_1, \alpha_2,  \beta$ be real numbers satisfying (\ref{eqC_1}), (\ref{eqC_3})-(\ref{eqC_7}), and $\frac{1}{\tau}+\frac{\gamma}{d}\ne 0$. 

Let $u\in C_c^{\infty}(\R^d)$ if $\frac{1}{\tau}+\frac{\gamma}{d}>0$, and  $u\in C_c^{\infty}(\R^d\setminus\{0\})$ if $\frac{1}{\tau}+\frac{\gamma}{d}<0$. Without loss of generality, we assume $u\ne 0$ and $0<\|u\|_{\dot{B}^{s,\alpha_1,\alpha_2}_{p, r}(K)}, \||x|^{\beta}u\|_{L^q(K)}<\infty$. 
 
 By Lemma~\ref{lemI_1}, we obtain (i) and (ii) under condition (\ref{eqB_1_0}). 

Now assume 
\be\label{eqI_3_1}
   \frac{1}{\tau}>\frac{a}{r}+\frac{1-a}{q}.
\ee
By (\ref{eqC_3}) and (\ref{eqC_5}), we must have 
\[
  \frac{1}{p}+\frac{\alpha-s}{d}\ne \frac{1}{q}+\frac{\beta}{d}, \quad 0<a<1.
\]
By scaling, we may assume 
\[
   \|u\|_{\dot{B}^{s,\alpha_1,\alpha_2}_{p, r}(K)}=\||x|^{\beta}u\|_{L^q(K)}=1.
\]
Let $a_1, a_2$ be determined later, and set 
\[
\frac{1}{\tau_i} := \frac{a_i}{r} + \frac{1-a_i}{q}, \quad \gamma_{i}:=a_i(\alpha - s) + (1-a_i) \beta + da_i \left(\frac{1}{p} - \frac{1}{r} \right), \quad i=1, 2. 
\]
Then 
\be\label{eqI_3_2}
  \frac{1}{\tau_i}+\frac{\gamma_i}{d}=a_i \left(\frac{1}{p}+\frac{\alpha-s}{d} \right)+(1-a_i) \left(\frac{1}{q}+\frac{\beta}{d} \right), \quad i=1, 2.
\ee
By (\ref{eqC_3}), (\ref{eqI_3_1}) and (\ref{eqI_3_2}), we may choose $a_1, a_2\in (0, 1)$ sufficiently close to $a$ satisfying  
\[
  \begin{cases}
a_{1} < a < a_{2} & \text{ if } \frac{1}{p} + \frac{\alpha -s}{d} > \frac{1}{q} + \frac{\beta}{d}, \\
a_{2} < a < a_{1} & \text{ if } \frac{1}{p} + \frac{\alpha -s}{d} < \frac{1}{q} + \frac{\beta}{d}, 
\end{cases}
\]
such that 
\be\label{eqI_3_3}
\begin{cases}
0 < \frac{1}{\tau_{1}} + \frac{\gamma_{1}}{d} < \frac{1}{\tau} + \frac{\gamma}{d} < \frac{1}{\tau_{2}} + \frac{\gamma_{2}}{d} & \text{ if } \frac{1}{\tau} + \frac{\gamma}{d} > 0, \\
\frac{1}{\tau_{1}} + \frac{\gamma_1}{d} < \frac{1}{\tau} +\frac{\gamma}{d} < \frac{1}{\tau_2} + \frac{\gamma_{2}}{d} < 0 & \text{ if } \frac{1}{\tau} + \frac{\gamma}{d} < 0,  
\end{cases}
\ee
and 
\be\label{eqI_3_4}
  \frac{1}{\tau_i}= \frac{a_i}{r} + \frac{1-a_i}{q}<\frac{1}{\tau}, \quad i=1, 2.
\ee
Let $0\le \zeta(x)\le 1$ be a smooth function satisfying $\zeta(x)=1$ for $|x|\le 1$,  $\zeta(x)=0$ for $|x|\ge 2$. 
 Then 
 \be\label{eqI_3_5}
   \||x|^{\gamma}u\|_{L^{\tau}(K)}\lesssim I_1+I_2, 
 \ee
  where
\[
I_{1} := \||x|^{\gamma}\zeta u\|_{L^{\tau}(K)},  \qquad  I_{2} := \||x|^{\gamma}(1-\zeta)u\|_{L^{\tau}(K)}.    
\]
By (\ref{eqI_3_3}), (\ref{eqI_3_4}) and H$\ddot{\mathrm{o}}$lder's inequality, we have  
  \begin{equation}\label{eqI_3_6}
    I_1\le  \||x|^{\gamma_1}u\|_{L^{\tau_1}(K)}\left(\int_{|x|\le 2}\left||x|^{\gamma-\gamma_1}\right|^{\tau\tau_1/(\tau_{1}-\tau)} dx \right)^{1/\tau-1/\tau_1}\lesssim \||x|^{\gamma_1}u\|_{L^{\tau_1}(K)}, 
  \end{equation}
  and 
  \begin{equation}\label{eqI_3_7}
    I_2\le  \||x|^{\gamma_2}u\|_{L^{\tau_2}(K)}\left(\int_{|x|\ge 1}\left||x|^{\gamma-\gamma_2}\right|^{\tau\tau_2/(\tau_2-\tau)} dx\right)^{1/\tau-1/\tau_2}\lesssim \||x|^{\gamma_2}u\|_{L^{\tau_2}(K)}.  
  \end{equation}
  By (\ref{eqC_7}), we have 
  \[
\gamma_i=a_i\alpha+(1-a_i)\beta
+da_i\left(\frac1p-\frac1r-\frac sd\right)\leq a_i\alpha+(1-a_i)\beta,\qquad i=1,2.
\]
By the definition of $\tau_i, \gamma_i, a_i$, and (\ref{eqI_3_2})-(\ref{eqI_3_4}), 
 the conditions in Lemma~\ref{lemI_1} are satisfied with $\tau, \gamma, a$ replaced by $\tau_i, \gamma_i, a_i$ respectively for $i=1, 2$. By  Lemma~\ref{lemI_1} we find a constant $C > 0$ such that  
\[
   \||x|^{\gamma_i}u\|_{L^{\tau_i}(K)}\le C\|u\|_{\dot{B}^{s,\alpha_1,\alpha_2}_{p, r}(K)}^{a_i}\||x|^{\beta}u\|_{L^q(K)}^{1-a_i}\le C.
\]
By (\ref{eqI_3_5})-(\ref{eqI_3_7}), we have 
\[
    \||x|^{\gamma}u\|_{L^{\tau}(K)} \le C.
\]
The proof is finished.
\qed

\section{Proof of Theorem~\ref{thm1_2}}\label{sec_5}
This proof follows  that of \cite[Theorem 3.1]{NS18}. 

\medskip

Let $A_k$ be defined by (\ref{Def:Ak}). Let $C>0$ denote a constant depending only on $\tau,\mu,  s, p, q, r$, $\gamma, \alpha_1, \alpha_2, \beta, a, K$, which may vary from line to line. As in the proof of Lemma~\ref{lemI_1},  we may assume $u\ge 0$. Set 
\[
  m:=\min\{1, \tau, q\}, \quad \sigma:=\min\{1, \tau\}, \quad \xi:=\mu-1.
\]
It follows from the proof of Lemma~\ref{lemI_1} that (\ref{Pf:Thm:2.1:y}) and (\ref{eq4_A_2}) still hold under assumption (\ref{Thm:2.3:hypo:a}).  If $a=0$, then by (\ref{eqC_3}), (\ref{eqC_4}), (\ref{eqB_1_0}), we have $\tau=q$ and $\gamma=\beta$. So (\ref{Thm:2.3:claim:a}) and (\ref{Thm:2.3:claim:b}) are immediate. Below we assume $0<a\le 1$. 


\medskip

\noindent (i) Let $R>0$ such that $\supp u \subset B_{R}(0)$. Fix $n$ such that $R \leq 2^{n} < 2R$. Then $\supp u \subset B_{2^{n}}(0)$, and 
\begin{equation}\label{Pf:Thm:2.1:j}
  \ln \frac{4R}{\lvert x \rvert} \leq \ln \frac{2^{n+2}}{\lvert x \rvert} \leq \frac{3}{2} \ln \frac{4R}{\lvert x \rvert}, \quad \forall \,  0<|x|<R. 
\end{equation} 
For any $k\le n$, by (\ref{Pf:Thm:2.1:y}) and (\ref{Thm:2.3:hypo:a}), we find a constant $C > 0$ such that   
\begin{equation}\label{Thm:2.3:a}
\begin{split}
& \int_{A_{k}} \frac{1}{\ln^{1+\xi} (\frac{2^{n+2}}{\lvert x \rvert})} \lvert x \rvert^{\gamma \tau} \lvert u \rvert^{\tau} dx 
  \le \frac{C}{(n-k+1)^{1+\xi}} \int_{A_{k}} \lvert x \rvert^{\gamma \tau} \lvert u \rvert^{\tau} dx\\
& \le \frac{C}{(n-k+1)^{1+\xi}} \left( (\avint_{A_{k}} u^{m})^{\frac{\tau}{m}}  + \lVert u \rVert_{\dot{B}_{p,r}^{s,\alpha_1,\alpha_2}(A_{k})}^{a\tau} \lVert \lvert x \rvert^{\beta} u \rVert_{L^{q}(A_{k})}^{(1-a) \tau}\right).
\end{split}     
\end{equation}
For any integer $l<n$, summing the above over $l\le k\le n$, we have 
\begin{align}
\int_{K\cap (B_{2^n}(0)\setminus B_{2^{l}}(0))} \frac{1}{ \ln^{1+\xi} (\frac{2^{n+2}}{\lvert x \rvert})} \lvert x \rvert^{\gamma \tau} \lvert u \rvert^{\tau} dx \le & 
C\sum_{k=l}^{n}\frac{1}{(n-k+1)^{1+\xi}} \left\lvert (\avint_{A_{k}} u^{m})^{\frac{1}{m}} \right\rvert^{\tau} \label{Thm:2.3:c} \\
+& C\sum_{k=l}^{n}\frac{1}{(n-k+1)^{1+\xi}}  \lVert u \rVert_{\dot{B}_{p,r}^{s,\alpha_1,\alpha_2}(A_{k})}^{a\tau} \lVert \lvert x \rvert^{\beta} u \rVert_{L^{q}(A_{k})}^{(1-a) \tau}. \nonumber 
\end{align}
%
%
By (\ref{eq4_A_2}), we have 
 \begin{equation}\label{Thm:2.3:d}
\begin{split}
 & \lvert (\avint_{A_{k}} u^{m})^{\frac{\sigma}{m}} - (\avint_{A_{k+1}} u^{m})^{\frac{\sigma}{m}} \rvert
  \le C \left( 2^{kd(\frac{s}{d} - \frac{1}{p} )} \lVert u \rVert_{\dot{B}_{p,r}^{s}(A_{k} \cup A_{k+1})} \right)^{a\sigma} \left( \avint_{A_{k} \cup A_{k+1}} \lvert u \rvert^{q}  \right)^{\frac{(1-a)\sigma}{q}}.
\end{split}
\end{equation}
Since $\tau/\sigma\ge 1$,  applying Lemma \ref{Lem:3.4} with $\tau$ replaced by $\tau/\sigma$ and 
\[
c=\left(\frac{n-k+1}{n-k+1/2} \right)^{\xi},
\]
 noting $c-1\sim (n-k+1)^{-1}$, by (\ref{Thm:2.3:d}), we have 
\begin{align}
\frac{1}{(n-k+1)^{\xi}} &\lvert (\avint_{A_{k}} u^{m})^{\frac{1}{m}} \rvert^{\tau} \le 
 \frac{1}{(n-k+\frac{1}{2})^{\xi}} (\avint_{A_{k+1}} u^{m})^{\frac{\tau}{m}}  \label{Thm:2.3:e} \\
&+ C(n-k+1)^{\frac{\tau}{\sigma} - 1 - \xi} \left( 2^{k(s- \frac{d}{p})} \lVert u \rVert_{\dot{B}_{p,r}^{s}(A_{k} \cup A_{k+1})}\right)^{a\tau} \left( \avint_{A_{k} \cup A_{k+1}} \lvert u \rvert^{q}  \right)^{\frac{(1-a}{q})\tau}. \nonumber 
\end{align}
By  \eqref{eqC_3} and \eqref{Thm:2.3:hypo:a}, we have 
\[
a\left(s-\frac{d}{p}\right)-(1-a)\frac{d}{q}
=a\alpha+(1-a)\beta.
\]
By the definition of the weighted Besov seminorm (\ref{Weighted:Besov:bdd:dom}), we have 
\begin{align}
& \left( 2^{k(s- \frac{d}{p})} \lVert u \rVert_{\dot{B}_{p,r}^{s}(A_{k} \cup A_{k+1})}\right)^{a\tau} \left( \avint_{A_{k} \cup A_{k+1}} \lvert u \rvert^{q}  \right)^{\frac{(1-a}{q})\tau} \label{Thm:2.3:f} \\
\approx& 2^{k \tau a \alpha} \left(   \left( \int_{\mathbb{R}^{d}} \frac{ ( \int_{(A_{k} \cup A_{k+1})_{y}} \lvert \tau_{-y} u - u \rvert^{p} dx )^{\frac{r}{p}}}{\lvert y \rvert^{sr}} \frac{dy}{\lvert y \rvert^{d}} \right)^{\frac{1}{r}} \right)^{a\tau} \lVert \, \lvert x \rvert^{\beta} u \rVert_{L^{q}(A_{k} \cup A_{k+1})}^{(1-a) \tau}  \nonumber\\
\approx& \lVert u \rVert_{\dot{B}_{p,r}^{s,\alpha_1,\alpha_2} (A_{k} \cup A_{k+1})}^{a\tau} \lVert \, \lvert x \rvert^{\beta} u \rVert_{L^{q}(A_{k} \cup A_{k+1})}^{(1-a) \tau}.  \nonumber 
\end{align}
Since $\xi>0$, for $k\le n$, there exists some $C>1$, such that 
\[
 \frac{1}{C(n-k+1)^{\xi+1}}\le  \frac{1}{(n-k+1)^{\xi}}-\frac{1}{(n-k+3/2)^{\xi}}\le \frac{C}{(n-k+1)^{\xi+1}}.
\]
By the choice of $\mu$, we have 
\[
\frac{\tau}{\sigma}-1-\xi
=\frac{\tau}{\sigma}-\mu\leq0.
\]
Summing (\ref{Thm:2.3:e}) over $l\le k\le n$, using \eqref{Thm:2.3:f}, the above,  the fact that $u=0$ on $A_{n+1}$, we have
\[
\sum_{k=l}^n\frac1{(n-k+1)^{1+\xi}}
\left(\avint_{A_k}u^m\right)^{\tau/m}\leq C\sum_{k=l}^n
\|u\|_{\dot B^{s,\alpha_1,\alpha_2}_{p,r}(A_k\cup A_{k+1})}^{a\tau}
\||x|^\beta u\|_{L^q(A_k\cup A_{k+1})}^{(1-a)\tau}.
\]
By this and (\ref{Thm:2.3:c}), we have 
 \[
\begin{split}
 \int_{K\cap (B_{2^n}(0)\setminus B_{2^{l}}(0))} \frac{1}{ \ln^{1+\xi} (\frac{2^{n+2}}{\lvert x \rvert})} \lvert x \rvert^{\gamma \tau} \lvert u \rvert^{\tau}
 & \leq C \sum_{k=l}^{n} \lVert u \rVert_{\dot{B}_{p,r}^{s,\alpha_1,\alpha_2} (A_{k} \cup A_{k+1})}^{a\tau} \lVert \, \lvert x \rvert^{\beta} u \rVert_{L^{q}(A_{k} \cup A_{k+1})}^{(1-a) \tau}\\
& \le  C\lVert u \rVert_{\dot{B}_{p,r}^{s,\alpha_1,\alpha_2}(K)}^{a\tau} \lVert \, \lvert x \rvert^{\beta} u \rVert_{L^{q}(K)}^{(1-a) \tau}.
\end{split}
\]
Letting $l\to -\infty$, by (\ref{Pf:Thm:2.1:j}) and the fact that that $1+\xi=\mu$, we obtain
 (\ref{Thm:2.3:claim:a}).  
So Theorem~\ref{thm1_2} (i) is proved.  

\noindent (ii) The proof of (ii) is similar. Suppose that $\supp u\subset \R^d\setminus B_{R}(0)$. Choose $n\in\mathbb Z$ such that $2^n\leq R<2^{n+1}$. Then $u=0$ on $A_{n-1}$ and 
\[
\ln\frac{4|x|}{R}
\leq\ln\frac{4|x|}{2^n}
\leq\frac32\ln\frac{4|x|}{R},
\qquad |x|\geq R.
\]
For \(k\geq n\), we have
\[
\ln\frac{4|x|}{2^n}\sim k-n+1,\qquad x\in A_k.
\]
By the same arguments as the proof of (i), replacing $n-k+1$ by $k-n+1$ and comparing the averages over $A_k$ and $A_{k-1}$ instead of $A_k$ and $A_{k+1}$ in (\ref{Thm:2.3:d})-(\ref{Thm:2.3:f}), then summing over $n\leq k\leq l$ and letting $l\to\infty$, we obtain (\ref{Thm:2.3:claim:b}). The proof is finished.
\qed

\appendix 

\section{Additional details}\label{sec_A}

\subsection{Proof of Lemma \ref{lemD_B}} 
 \label{secA_D}
1. Let $C\ge 1$ denote a constant depending only on $d, s, p, r$ and $\Omega$. We first prove 
\be\label{eqD_B_0_1}
  \|u\|_{\dot{B}^s_{p, r}(\Omega)}\le C[u]_{B^s_{p,r}(\Omega)}. 
\ee
Set $R:=\operatorname{diam}\Omega$ and
\begin{equation}\label{Def:D(y)}
D(y):=\|\tau_{-y}u-u\|_{L^p(\Omega_y)},
    \qquad y\in\mathbb{R}^d.    
\end{equation}
We first consider the case $1\leq r<\infty$.
Let $y=(t, \theta)$ be the polar coordinates, where $t=|y|$ and $\theta=y/t\in \bS^{d-1}$. 
By the definition of $\omega_p(u,t;\Omega)$ from \eqref{Def:omega:p}, we have 
\begin{align*}
    \|u\|_{\dot B^s_{p,r}(\Omega)}^r
    &=\int_{\mathbb{R}^d}
    \frac{D(y)^r}{|y|^{sr+d}}dy
    =\int_0^\infty\int_{\mathbb{S}^{d-1}}
    \frac{D(t\theta)^r}{t^{sr}}\,d\theta\,\frac{dt}{t}
    \leq C\int_0^\infty
    \frac{\omega_p(u,2t;\Omega)^r}{t^{sr}}\,
    \frac{dt}{t}
    \leq C[u]_{B^s_{p,r}(\Omega)}^r.
\end{align*}
When $r=\infty$, we similarly have 
\[
\|u\|_{\dot B^s_{p,\infty}(\Omega)}\leq \sup_{t>0}\frac{\omega_p(u,2t;\Omega)}{t^s}=2^s[u]_{B^s_{p,\infty}(\Omega)}.
\]
So we have (\ref{eqD_B_0_1}) for all $1\le r\le\infty$.

\medskip

\noindent 2. Now we show 
\be\label{eqD_B_0_2}
  [u]_{B^s_{p,r}(\Omega)}\le C\|u\|_{\dot{B}^s_{p, r}(\Omega)}.
\ee
We first consider the case $1\le r<\infty$. Decompose
\[
  [u]_{B^s_{p,r}(\Omega)}^r= \int_0^R
    \frac{\omega_p(u,t;\Omega)^r}{t^{sr}}\,\frac{dt}{t}+\int_R^{\infty}
    \frac{\omega_p(u,t;\Omega)^r}{t^{sr}}\,\frac{dt}{t}=:I_1+I_2.
\]
Since $\Omega$ is a bounded Lipschitz set, as a consequence of its uniform interior condition (see \cite[Definition 2.3 and Lemma 2.4]{Guermond}), there
exists a constant $C>0$, depending only on $\Omega$,
such that
\begin{equation}\label{eqD_B_1}
    |B_t(x)\cap\Omega|\geq Ct^d,
    \qquad \forall\,x\in\Omega,\quad 0<t\leq R.
\end{equation}
Let $0<t\leq R$ and $|y|<t$.
For a.e.\ $x\in\Omega_y$, by (\ref{eqD_B_1}), we have 
\begin{align*}
    |u(x+y)-u(x)|
    &\leq \avint_{B_t(x)\cap\Omega}
    \big(|u(x+y)-u(z)|+|u(z)-u(x)|\big)\,dz\\
    &\leq \frac{C}{t^d}
    \int_{B_{2t}(x+y)\cap\Omega}
    |u(x+y)-u(z)|\,dz+\frac{C}{t^d}
    \int_{B_t(x)\cap\Omega}
    |u(z)-u(x)|\,dz,
\end{align*}
where we used the fact that
$B_t(x)\subset B_{2t}(x+y)$ whenever $|y|<t$. Taking the $L^p(\Omega_y)$-norm  of the above in $x$, and applying Minkowski's inequality for integrals, we obtain
\begin{align*}
D(y)
&\leq \frac{C}{t^d} \int_{\{|z|<2t\}}
\|u(\cdot+z)-u(\cdot)\|_{L^p(\Omega_z)}\,dz
+\frac{C}{t^d}
\int_{\{|z|<t\}}
\|u(\cdot+z)-u(\cdot)\|_{L^p(\Omega_z)}\,dz\\
& \leq \frac{C}{t^d}\int_{\{|z|<2t\}}D(z)\,dz.
\end{align*}
Taking the supremum over $|y|<t$, we deduce that
\begin{equation}\label{Besov:modulus:bound}
    \omega_p(u,t;\Omega)
    \leq \frac{C}{t^d}\int_{\{|z|<2t\}}D(z)\,dz,
    \qquad 0<t\leq R.
\end{equation}
Consequently, 
\be\label{eqD_B_2}
\begin{split}
     I_1 & =\int_0^R
    \frac{\omega_p(u,t;\Omega)^r}{t^{sr}}\,\frac{dt}{t}
     \leq C\int_0^R
    t^{-sr-d-1}\int_{|y|<2t}D(y)^r\,dy\,dt\\
     & =C\int_{|y|<2R}D(y)^r
    \int_{|y|/2}^R t^{-sr-d-1}\,dt\,dy
  \leq C\int_{\mathbb{R}^d}
    \frac{D(y)^r}{|y|^{sr+d}}\,dy
    =C\|u\|_{\dot B^s_{p,r}(\Omega)}^r.
    \end{split}
\ee
To estimate $I_2$, observe that $\Omega_y=\emptyset$ whenever $|y|\geq R$. So 
\be\label{eqD_B_4}
    \omega_p(u,t;\Omega)=\omega_p(u,R;\Omega),
    \qquad t\geq R.
\ee
It follows from \eqref{Besov:modulus:bound} and
H\"older's inequality that
\be\label{eqD_B_3}
\begin{split}
    I_2 & =\int_R^\infty
    \frac{\omega_p(u,t;\Omega)^r}{t^{sr}}\,
    \frac{dt}{t}
     =\frac{1}{sr}R^{-sr}\omega_p(u,R;\Omega)^r
    \leq CR^{-sr-d}\int_{\{|y|<2R\}}D(y)^r\,dy\\
    &\leq C\int_{\mathbb{R}^d}
    \frac{D(y)^r}{|y|^{sr+d}}\,dy
    =C\|u\|_{\dot B^s_{p,r}(\Omega)}^r.
\end{split}
\ee
By (\ref{eqD_B_2}) and (\ref{eqD_B_3}), we have 
\[
    [u]^r_{B^s_{p,r}(\Omega)}=I_1+I_2
    \leq C\|u\|^r_{\dot B^s_{p,r}(\Omega)}.
\]
Finally, when $r=\infty$, 
\[
  [u]_{B^s_{p,\infty}(\Omega)}=\|t^{-s}\omega_p(u, t; \Omega)\|_{L^{\infty}(0, \infty)}\le \max\{J_1, J_2\},
\]
where 
\[
  J_1:=\|t^{-s}\omega_p(u, t; \Omega)\|_{L^{\infty}(0, R)}, \quad J_2:=\|t^{-s}\omega_p(u, t; \Omega)\|_{L^{\infty}(R, \infty)}.
\]
By
\eqref{Besov:modulus:bound}, 
we have
\be
\begin{split}
    J_1& =\sup_{0<t<R}t^{-s}\omega_p(u,t;\Omega)
    \leq C\sup_{0<t<R} t^{-s-d}\int_{\{|y|<2t\}}D(y)\,dy\\
    & \leq C\sup_{0<t<R}t^{-s-d}
    \|u\|_{\dot B^s_{p,\infty}(\Omega)}
    \int_{\{|y|<2t\}}|y|^s\,dy
    \leq C\|u\|_{\dot B^s_{p,\infty}(\Omega)}.
\end{split}
\ee
By (\ref{eqD_B_4}) and \eqref{Besov:modulus:bound}, we have 
\[
   J_2= \sup_{R<t<\infty} t^{-s}\omega_p(u,t;\Omega)
    \leq R^{-s}\omega_p(u,R;\Omega)\le CR^{-s-d}\int_{\{|y|<2R\}}D(y)dy\le C\|u\|_{\dot B^s_{p,\infty}(\Omega)}.
\]
Thus, we have 
\[
  [u]_{B^s_{p,\infty}(\Omega)}=\max\{J_1, J_2\}\le C\|u\|_{\dot B^s_{p,\infty}(\Omega)}.
\]
The proof is finished.
\qed

\begin{rmk}
The proof of Lemma~\ref{lemD_B} only
requires that $\Omega$ be a bounded measurable set
satisfying the uniform interior condition
\eqref{eqD_B_1} which was a consequence of $\Omega$ being Lipschitz. Moreover, the equivalence constant is invariant under
dilations of $\Omega$.
\end{rmk}

\begin{rmk}\label{Rem:Besov:general:s}
In \cite{DNS, Dispa}, the following definition of $B_{p, r}^s(\Omega)$ was given via the modulus of smoothness. 
Let \(\Omega\subset\mathbb R^d\) be a measurable set. For \(M\in\mathbb N\) and \(h\in\mathbb R^d\), set
$
\Omega_h^M
:=
\{x\in\Omega:x+jh\in\Omega,\ j=1,\ldots,M\}
$. 
Let
\[
\Delta_h^M u(x)
:=
\sum_{j=0}^M(-1)^{M-j}\binom Mj u(x+jh),
\qquad x\in\Omega_h^M,
\]
and 
\[
\omega_p^M(u,t;\Omega)
:=\sup_{|h|<t}
\|\Delta_h^M u\|_{L^p(\Omega_h^M)}.
\]
For \(0<s<M\), \(1\leq p,r\leq\infty\), define
\[
\|u\|_{B^s_{p,r}(\Omega)}^{\mathrm{cl}}
:=
\|u\|_{L^p(\Omega)}
+
\left(
\int_0^1
\left(\frac{\omega_p^M(u,t;\Omega)}{t^s}\right)^r
\frac{dt}{t}
\right)^{1/r}.
\]
When \(\Omega\) is a bounded Lipschitz set, \cite[Proposition 9]{DNS} established that $\|u\|_{B^s_{p,r}(\Omega)}^{\mathrm{cl}}$ is equivalent to the standard restriction-space norm $\|u\|_{B^s_{p,r}(\Omega)}^{\mathrm{res}}$. Their result even allows \(0<p,r\leq\infty\), subject to
\[
d\max\left\{0,\frac1p-1\right\}<s<M.
\]
When $p\ge 1$, this condition reduces to $0<s<M$. 
\end{rmk}

\subsection{Proof of Lemma \ref{lemD_E}}\label{secA_E}

\begin{proof}
We use the standard construction of
Sobolev extension operators by local reflection
(see e.g., \cite[Section~5.2]{Weber}).
We include the details to verify that the same extension
operator is bounded on $L^q$ for all $0<q\leq\infty$. Let $C>0$ denote a constant depending only on $s, p, q, r$ and $\Omega$ which may vary from line to line.

Since $\Omega$ is a bounded Lipschitz set, there
exist finitely many bounded open neighborhoods
$U_1,\ldots,U_N$ covering $\partial\Omega$ such that,
after a suitable translation and rotation, for each
$1\leq j\leq N$, we have
\[
    U_j=\{(x',x_d):x'\in V_j,\,
    |x_d-\varphi_j(x')|<\delta_j\},\quad 
    U_j\cap\Omega
    =\{(x',x_d)\in U_j:x_d>\varphi_j(x')\},
\]
where $V_j\subset\mathbb{R}^{d-1}$ is open,
$\delta_j>0$, and $\varphi_j$ is a Lipschitz function
on $V_j$.
Define
\[
    R_j(x',x_d)
    :=(x',2\varphi_j(x')-x_d).
\]
Then $R_j:U_j\to U_j$ is a Lipschitz bijection satisfying 
\[
    R_j^2=\mathrm{Id},\qquad
    R_j(U_j\setminus\overline{\Omega})
    =U_j\cap\Omega,
    \qquad
    |\det DR_j|=1\quad\text{a.e. in }U_j.
\]

Choose an open set $U_0\Subset\Omega$ (i.e., $\overline{U_{0}} \subset \Omega$) such that
$\{U_j\}_{j=0}^N$ covers $\overline{\Omega}$,
and let $\{\eta_j\}_{j=0}^N$ be a smooth partition
of unity subordinate to this covering in a neighborhood
of $\overline{\Omega}$. Particularly,
\[
    0\leq\eta_j\leq1,\qquad
    \eta_j\in C_c^\infty(U_j),\qquad
    \sum_{j=0}^N\eta_j=1
    \quad\text{on }\overline{\Omega}.
\]
Let $E_0u$ be the zero extension of $\eta_0 u$ to
$\mathbb{R}^d$. For $1\leq j\leq N$, define, a.e.
in $\mathbb{R}^d$,
\[
    E_ju(x):=
    \begin{cases}
        \eta_j(x)u(x),
        & x\in U_j\cap\Omega,\\
        (\eta_ju)(R_jx),
        & x\in U_j\setminus\overline{\Omega},\\
        0,
        & x\notin U_j,
    \end{cases}
\]
and set
\[
    Eu:=\sum_{j=0}^N E_ju.
\]
Then $E$ is linear, $Eu|_\Omega=u$, and the support
of $Eu$ is contained in a fixed bounded neighborhood of $\overline{\Omega}$.

Since $R_j$ is measure preserving, for every
$0<q<\infty$ and $1\leq j\leq N$, we have
\begin{align*}
    \|E_ju\|_{L^q(\mathbb{R}^d)}^q
    =\int_{U_j\cap\Omega}|\eta_ju|^q\,dx
    +\int_{U_j\setminus\overline{\Omega}}
    |(\eta_ju)(R_jx)|^q\,dx
    =2\int_{U_j\cap\Omega}|\eta_ju|^q\,dx
    \leq 2\|u\|_{L^q(\Omega)}^q.
\end{align*}
So
\be\label{eqD_E_3}
    \|Eu\|_{L^q(\mathbb{R}^d)}^q
    \leq C\sum_{j=0}^N
    \|E_ju\|_{L^q(\mathbb{R}^d)}^q
    \leq C\|u\|_{L^q(\Omega)}^q.
\ee
If $q=\infty$, then by the definition of $E$, the above also holds. 

By the standard Sobolev extension argument, using the boundedness of even reflection on \(W^{1,p}\) and the invariance of \(W^{1,p}\) under bi-Lipschitz changes of coordinates (see, e.g., \cite[Proposition~4.1.23 and Section 5.2]{Weber}), we have 
\be\label{eqD_E_Sobolev}
\|Eu\|_{W^{1,p}(\mathbb R^d)}
\leq C\|u\|_{W^{1,p}(\Omega)},
\qquad 1\leq p\leq\infty.
\ee


Finally, for $0<s<1$ and $1\leq p,r\leq\infty$,
the Besov space $B^s_{p,r}(D)$ is a real interpolation
space between $L^p(D)$ and $W^{1,p}(D)$, with interpolation
parameters $s$ and $r$, where $D=\Omega$ or
$D=\mathbb{R}^d$. 
More precisely, define the $K$-functional 
\[
    K_D(t,u):=
    \inf_{v\in W^{1,p}(D)}
    \left(
        \|u-v\|_{L^p(D)}
        +t\|v\|_{W^{1,p}(D)}
    \right),\qquad t>0.
\]
By the classical real interpolation characterization
of Besov spaces
(see \cite[Equation~(2.16) and Proposition~2.17(a)]{JK}),
we have
\begin{equation}\label{eqD_E_4}
    \|u\|^{res}_{B^s_{p,r}(D)}
    \asymp
    \left\|t^{-s}K_D(t,u)\right\|_
    {L^r((0,\infty);dt/t)}. 
\end{equation}
By the linearity of $E$, 
\eqref{eqD_E_3} with $q=p$, 
\eqref{eqD_E_Sobolev}, we have 
\[
\begin{aligned}
K_{\mathbb R^d}(t,Eu)
&\leq \|Eu-Ev\|_{L^p(\mathbb R^d)}
+t\|Ev\|_{W^{1,p}(\mathbb R^d)}\\
&\leq C\left(\|u-v\|_{L^p(\Omega)}
+t\|v\|_{W^{1,p}(\Omega)}\right), \quad \forall \,  v\in W^{1, p}(\Omega). 
\end{aligned}
\]
Taking the infimum over \(v\in W^{1,p}(\Omega)\), we obtain
\[
K_{\mathbb R^d}(t,Eu)\leq CK_\Omega(t,u).
\]
 By this, (\ref{eqD_E_4}) and Lemma \ref{lemD_B}, we have 
\[
    \|Eu\|_{B^s_{p,r}(\mathbb{R}^d)}
    \leq C\|u\|_{B^s_{p,r}(\Omega)}^{\mathrm{res}}
    \leq C\|u\|_{B^s_{p,r}(\Omega)}. 
\]
The proof is finished. 
\end{proof}

\subsection{Proof of Lemma~\ref{lemS_1}}\label{Sec:A.1}

\begin{proof}

1. Sufficiency. 


We first consider the case $\Omega=\R^d$. Assume $p\le t$. If $p=t$, then (\ref{eqS_1}) follows from the continuous embedding \(B^s_{p,r}(\mathbb R^d)\hookrightarrow L^p(\mathbb R^d)\) for \(s>0\). If $p<t<\infty$, then under conditions (i) or (ii), (\ref{eqS_1}) follows from the  classical Sobolev embedding  for Besov spaces on $\mathbb{R}^d$
(see, e.g., \cite[Theorem~1.1(i),(iii)]{ST2019}). If $t=\infty$, the conclusion follows from the Bernstein's inequality, which gives
\[
    B^s_{p,r}(\mathbb{R}^d)
    \hookrightarrow B^{d/p}_{p,1}(\mathbb{R}^d)
    \hookrightarrow B^0_{\infty,1}(\mathbb{R}^d)
    \hookrightarrow L^\infty(\mathbb{R}^d),
\]
under either (i) or (iii).

Now assume (ii) or (iii) holds, we prove (\ref{eqS_2}). Note we have $s=d(1/p-1/t)$. By (\ref{eqS_1}), we have 
\[
\|u\|_{L^t(\mathbb R^d)}
\leq C\left(
\|u\|_{L^p(\mathbb R^d)}
+\|u\|_{\dot B^s_{p,r}(\mathbb R^d)}
\right).
\]
Applying this inequality to \(u(2^k\cdot)\), \(k\in\mathbb N\), and using the scaling properties of the norms, we obtain
\[
\|u\|_{L^t(\mathbb R^d)}
\leq C\left(
2^{-ks}\|u\|_{L^p(\mathbb R^d)}
+\|u\|_{\dot B^s_{p,r}(\mathbb R^d)}
\right).
\]
Letting \(k\to\infty\), we have (\ref{eqS_2}).

Now assume that $\Omega$ is a bounded Lipschitz set. Let $C>0$ denote a constants depending only on $s, p, r, t$ and $\Omega$ which may vary from line to line. If $t\le p$, then by H\"{o}lder's inequality, we have 
\[
  \|u\|_{L^t(\Omega)}\le C\|u\|_{L^p(\Omega)}\le C\|u\|^{res}_{B^s_{p,r}(\Omega)}.
\]
If $p<t$, let $E$ be the Stein's extension operator from $B^s_{p, r}(\Omega)$ to $B^s_{p, r}(\R^d)$ (see \cite{JK}, Proposition 2.17(b)). Note $t>p\ge 1$, by (\ref{eqS_1}) for $\Omega=\R^d$, we have 
\[
  \|u\|_{L^t(\Omega)}\le \|Eu\|_{L^t(\R^d)}\le C\|u\|_{B^s_{p,r}(\R^d)}
    \leq C\|u\|^{\mathrm{res}}_{B^s_{p,r}(\Omega)},
    \qquad \forall\,u\in B^s_{p,r}(\Omega).
\]

 
 \noindent 2. Necessity.
 
 Assume (\ref{eqS_1}) holds for all $u\in B^s_{p, r}(\Omega)$, we show one of (i)-(iii) holds. 
 If $\Omega=\R^d$, the necessity of these conditions is classical (see \cite[Theorem~1.1]{ST2019} for $t<\infty$ and \cite[Lemma~2]{BMS} for $t=\infty$). 
 For reader's convenience, here we give the counterexamples that apply to both $\Omega=\R^d$ and  bounded Lipschitz sets.

  \medskip
  
  \noindent 2-1. We first show that if \eqref{eqS_1} holds, then
\[
    s\geq d\left(\frac1p-\frac1t\right).
\]
Without loss of generality, assume that $0\in\Omega$.
Let $\varphi\in C_c^\infty(B_1)$ be nonzero and set
$u_\epsilon(x):=\varphi\left(\frac{x}{\epsilon}\right)$ 
for $\epsilon>0$ sufficiently small so that
$\operatorname{supp}u_\epsilon\subset\Omega$.
By scaling, we have
\[
    \|u_\epsilon\|_{L^t(\Omega)}
    =\epsilon^{d/t}\|\varphi\|_{L^t(\mathbb{R}^d)}.
\]
On the other hand, by the definition of $\|\cdot\|_{B^{s}_{p, r}(\Omega)}^{res}$ and scaling, we have 
\begin{align*}
    \|u_\epsilon\|^{\mathrm{res}}_{B^s_{p,r}(\Omega)}
    & \lesssim
    \|u_\epsilon\|^{\mathrm{res}}_{B^s_{p,r}(\mathbb{R}^d)}
    \lesssim
    \|u_\epsilon\|_{L^p(\mathbb{R}^d)}
    +\|u_\epsilon\|^{\mathrm{res}}_{\dot B^s_{p,r}(\mathbb{R}^d)}\\
    & \lesssim
    \epsilon^{d/p}\|\varphi\|_{L^p(\mathbb{R}^d)}
    +\epsilon^{d/p-s}
    \|\varphi\|^{\mathrm{res}}_{\dot B^s_{p,r}(\mathbb{R}^d)}
    \lesssim \epsilon^{d/p-s}.
\end{align*}
Consequently, \eqref{eqS_1} implies
\[
    \epsilon^{d/t}\lesssim\epsilon^{d/p-s}.
\]
Sending $\epsilon\to0^+$, we have
$s\geq d(\frac1p-\frac1t)$.

\medskip

\noindent 2-2. Next, suppose that
$s=d(\frac1p-\frac1t)>0$ and $t<\infty$.
We show that $r\leq t$.

Let $\varphi\in C_c^\infty(B_{1}(0)\setminus
\overline{B_{1/2}(0)})$ be nonzero.
Fix $j_0\in\mathbb{N}$ sufficiently large so that
$B_{2^{-j_0}}(0)\subset\Omega$.
For $N\in\mathbb{N}$, define
\[
    u_N(x):=\sum_{j=j_0+1}^{j_0+N}
    2^{jd/t}\varphi(2^jx).
\]
Let $c>0$ denote a constant independent of $N$ which may vary from line to line.  
Note for any $i\ne j$, $\supp \varphi(2^jx)\cap \supp \varphi(2^ix)=\emptyset$, and $\supp \varphi(2^jx)\subset \Omega$ for all $j_0+1\le j\le j_0+N$, 
 we have
\be\label{eqS_3}
    \|u_N\|_{L^t(\Omega)}^t
    =\sum_{j=j_0+1}^{j_0+N}
    2^{jd}\int_{\mathbb{R}^d}|\varphi(2^jx)|^t\,dx
    =N\|\varphi\|_{L^t(\mathbb{R}^d)}^t\ge cN.
\ee
On the other hand, since $s=d/p-d/t>0$, we have
\[
    \|u_N\|_{L^p(\mathbb{R}^d)}
    \leq\sum_{j=j_0+1}^{j_0+N}
    2^{-js}\|\varphi\|_{L^p(\mathbb{R}^d)}
    \leq c.
\]

By the scaling property of the homogeneous
Littlewood--Paley operators,
\[
    \dot\Delta_k(\varphi(2^j\cdot))(x)
    =(\dot\Delta_{k-j}\varphi)(2^jx), \quad \forall \,  j, k\in \Z.
\]
Consequently,
\begin{align*}
    2^{ks}\|\dot\Delta_k u_N\|_{L^p(\mathbb{R}^d)}
    &\leq\sum_{j=j_0+1}^{j_0+N}
    2^{ks+jd/t-jd/p}
    \|\dot\Delta_{k-j}\varphi\|_{L^p(\mathbb{R}^d)}
    =\sum_{j=j_0+1}^{j_0+N}
    2^{(k-j)s}
    \|\dot\Delta_{k-j}\varphi\|_{L^p(\mathbb{R}^d)}.
\end{align*}
By Young's inequality for convolution, we deduce that
\begin{align*}
    \|u_N\|_{\dot B^s_{p,r}(\mathbb{R}^d)}
    &\leq
    \|\varphi\|_{\dot B^s_{p,1}(\mathbb{R}^d)}
    \|\mathbf{1}_{\{j_0+1,\ldots,j_0+N\}}\|_{\ell^r}
    \leq cN^{1/r}.
\end{align*}
It follows that
\begin{align*}
    \|u_N\|_{B^s_{p,r}(\Omega)}
    &\le c\|u_N\|_{B^s_{p,r}(\mathbb{R}^d)}
    \le c\|u_N\|_{L^p(\mathbb{R}^d)}
    +\|u_N\|_{\dot B^s_{p,r}(\mathbb{R}^d)}
    \le c N^{1/r}.
\end{align*}
By this, (\ref{eqS_3}), and  \eqref{eqS_1}, we have
\[
    N^{1/t}\le c N^{1/r}.
\]
Letting $N\to\infty$ yields $r\leq t$.

\medskip

\noindent 2-3. Finally, suppose that $t=\infty$ and $s=d/p$. We show that if (\ref{eqS_1}) holds for $u\in B^s_{p, r}(\Omega)$, then $r=1$. 

Let $\varphi\in C_c^\infty(B_1)$  satisfy
$0\leq\varphi\leq1$ and $\varphi\equiv1$ on $B_{1/2}(0)$. Fix $j_0\in\mathbb{N}$ sufficiently large so that
$B_{2^{-j_0}}(0)\subset\Omega$.
For $N\in\mathbb{N}$, define
\[
    u_N(x):=\sum_{j=j_0+1}^{j_0+N}\varphi(2^jx).
\]
Since $u_N\equiv N$ on $B_{2^{-j_0-N-1}}(0)$ and $0\le u_N\le N$, we have
\[
    \|u_N\|_{L^\infty(\Omega)}=N.
\]
By the same arguments as that in step 2-2, we also have
\[
    \|u_N\|^{\mathrm{res}}_{B^{d/p}_{p,r}(\Omega)}
    \le CN^{1/r}.
\]
By the above estimates and \eqref{eqS_1}, we have
\[
    N\le CN^{1/r}.
\]
Letting $N\to\infty$ yields $r\leq1$.
Since $r\geq1$, we conclude that $r=1$.
\end{proof}

\subsection{Proof of Lemma~\ref{Embedding:cpt}}\label{Sec:A.2}
\begin{proof}
In a standard way, we take $\{u_{j}\}_{j=1}^{\infty}$ that is bounded in $B_{p,r}^{s}(\Omega)$ so that 
\begin{equation}\label{Lem:Embed:cpt:a}
\sup_{j} \lVert u_{j} \rVert_{L^{p}(\Omega)} < \infty \qquad \text{ and } \qquad \sup_{j} \lVert u_{j} \rVert_{B_{p,r}^{s}(\Omega)} < \infty,     
\end{equation}
and will prove that $\{u_{j}\}_{j=1}^{\infty}$ has a subsequence that is convergent in $L^{p}(\Omega)$. 
Let $E:B_{p,r}^{s}(\Omega)\to B_{p,r}^{s}(\R^d)$ be a bounded linear extension operator. 
We define 
\begin{equation}\label{Def:Fj}
F_{j}(y) := \frac{ \lVert \tau_{-y} Eu_{j} - Eu_{j} \rVert_{L^{p}( \mathbb{R}^{d} )}}{ \lvert y \rvert^{s}} 
\end{equation}
so that $F_{j}(y) \in L^{r} (\frac{dy}{\lvert y \rvert^{d}}, \mathbb{R}^{d})$. We let $\rho \in C^{\infty}(\mathbb{R}^{d})$ have support in $B_{1}(0)$, be nonnegative and radial, and satisfy $\int_{\mathbb{R}^{d}} \rho = 1$, and then $\rho_{\epsilon}$ be a standard mollifier.  Denote $v_{j,\epsilon}:=\rho_{\epsilon} \ast Eu_{j}$. We have 
\[
Eu_{j}(x)-v_{j,\epsilon} 
= \int_{B_{\epsilon}(0)} \rho_{\epsilon} (y) [ Eu_{j}(x) - \tau_{-y} Eu_{j}(x) ] dy.
\]
Then
\begin{align*}
\lVert u_{j}-v_{j,\epsilon} \rVert_{L^{p}(\Omega)}\le& \lVert Eu_{j} - \rho_{\epsilon} \ast Eu_{j} \rVert_{L^{p}(\mathbb{R}^{d})} \\
\le&  \int_{B_{\epsilon}(0)} \rho_{\epsilon}(y) \lvert y \rvert^{s} F_{j}(y) dy \lesssim \epsilon^{s} \lVert Eu_j \rVert_{B_{p,r}^{s}(\mathbb{R}^{d})}\lesssim \epsilon^{s} \lVert u_{j}\rVert_{B^{s}_{p,r}(\Omega)}.    
\end{align*}
By this and \eqref{Lem:Embed:cpt:a}, we have 
\begin{equation}\label{Lem:Embed:cpt:b}
\sup_{j} \lVert u_{j} - v_{j,\epsilon} \rVert_{L^{p}(\Omega)} \lesssim \epsilon^{s}. 
\end{equation}
On the other hand, for all $\epsilon > 0$ fixed, denoting by $p'$ the H$\ddot{\mathrm{o}}$lder conjugate exponent of $p$, 
\begin{align*}
& \lVert v_{j,\epsilon} \rVert_{L^{\infty}(\mathbb{R}^{d})} \leq \lVert \rho_{\epsilon} \rVert_{L^{p'}(\mathbb{R}^{d})} \lVert Eu_{j}\rVert_{L^{p}(\mathbb{R}^{d})} \lesssim \lVert \rho_{\epsilon} \rVert_{L^{p'}(\mathbb{R}^{d})} \lVert u_{j}\rVert_{ B_{p,r}^{s} ( \Omega )} \overset{\eqref{Lem:Embed:cpt:a}}{\lesssim} \lVert \rho_{\epsilon} \rVert_{L^{p'}(\mathbb{R}^{d})}  ,  \\
&\lVert \nabla v_{j,\epsilon} \rVert_{L^{\infty}(\mathbb{R}^{d})} \leq \lVert \nabla \rho_{\epsilon} \rVert_{L^{p'}(\mathbb{R}^{d})} \lVert E u_{j} \rVert_{L^{p} (\mathbb{R}^{d})} \lesssim \lVert \nabla \rho_{\epsilon} \rVert_{L^{p'}(\mathbb{R}^{d})} \lVert  u_{j} \rVert_{B_{p,r}^{s} ( \Omega )} \overset{\eqref{Lem:Embed:cpt:a}}{\lesssim}\lVert \nabla \rho_{\epsilon} \rVert_{L^{p'}(\mathbb{R}^{d})}. 
\end{align*}
Thus, by Arzel\'{a} Ascoli theorem, there exists a subsequence $\{ v_{j_{m}, \epsilon} \}_{m} \subset \{ v_{j, \epsilon} \}_{j}$ convergent in $L^{p}(\Omega)$. Fix $\epsilon_{m} := 2^{-m}$. Then as in a diagonalization argument, for $m = 1$ we get a first  subsequence and then for $m = 2$ we get another subsequence of the first subsequence, etc. and take its diagonal so that for all $l$ fixed, $v_{j_{m}, \epsilon_{l} }$ converges; i.e., 
\begin{equation}\label{Lem:Embed:cpt:c}
\lVert v_{j_{m}, \epsilon_{l}} - v_{j_{n}, \epsilon_{l} } \rVert_{L^{p}(\Omega)} \to 0 \text{ as } m,n \to  \infty. 
\end{equation}
Therefore,
\begin{align*}
\lVert u_{j_{m}} - u_{j_{n}} \rVert_{L^{p}(\Omega)}  \leq&  \lVert u_{j_{m}} - v_{j_{m}, \epsilon_{l}} \rVert_{L^{p}(\Omega)} + \lVert v_{j_{m}, \epsilon_{l}} - v_{j_{n}, \epsilon_{l}} \rVert_{L^{p}(\Omega)} + \lVert v_{j_{n}, \epsilon_{l}}  - u_{j_{n}} \rVert_{L^{p}(\Omega)} \\
\overset{\eqref{Lem:Embed:cpt:b} \eqref{Lem:Embed:cpt:c}}{\lesssim}& \epsilon_{l}^{s} + \lVert v_{j_{m}, \epsilon_{l}} - v_{j_{n}, \epsilon_{l}} \rVert_{L^{p}(\Omega)} \to 0 
\end{align*}
as $m, n \to \infty$ and $l \to \infty$ so that $\epsilon_{l} \searrow 0$.  
\end{proof}

\subsection{An alternative proof for the sufficiency part of Theorem \ref{thmBP}}\label{Pf:Alternative}

Theorem \ref{thmBP} in Section \ref{sec_3} was proved by the authors. After we finished the paper, we used ChatGPT to help check the proofs using Lean. While doing so, it suggested a different proof for the sufficiency part of Theorem~\ref{thmBP}, by making use of  Lemma \ref{lem3_A}. For readers' convenience, we present its proof here. 

\noindent\textit{Proof of the sufficiency part of
Theorem~\ref{thmBP}.}
Without loss of generality, we may assume that
$\|w\|_{\dot B^s_{p,r}(\Omega)}<\infty$.

\medskip
\noindent\textbf{Step 1.}
We first show that $w\in L^p(\Omega)$ and
\begin{equation}\label{eqBP_classical}
\|w-\avint_\Omega w\|_{L^p(\Omega)}
\leq C\|w\|_{\dot B^s_{p,r}(\Omega)}. 
\end{equation}

Let $R=\operatorname{diam}(\Omega)$. By H\"older's
inequality, we have
\be\label{eq3_1_1}
\begin{split}
&\int_{B_{R}(0)}
\|\tau_{-y}w-w\|_{L^p(\Omega_y)}\,dy
=\int_{B_{R}(0)}|y|^{s+d/r}|y|^{-s-d/r}\|\tau_{-y}w-w\|_{L^p(\Omega_y)}dy\\
& \leq \|w\|_{\dot B^s_{p,r}(\Omega)} \||y|^{s+d/r}\|_{L^{r'}(B_{R}(0))}
 \leq C R^{s+d}
\|w\|_{\dot B^s_{p,r}(\Omega)},
\end{split}
\ee
where $1/r+1/r'=1$. By Minkowski's inequality for integrals and (\ref{eq3_1_1}), we have 
\be\label{eq3_1_2}
\begin{split}
\left\|\int_\Omega|w(x)-w(z)|\,dz
\right\|_{L^p_x(\Omega)}
&=
\left\|\int_{B_{R}(0)}
\chi_{\Omega_y}(x)|w(x)-w(x+y)|\,dy
\right\|_{L^p_x(\Omega)}\\
&\leq 
\int_{B_{R}(0)}
\|\tau_{-y}w-w\|_{L^p(\Omega_y)}\,dy \leq C\|w\|_{\dot B^s_{p,r}(\Omega)}.
\end{split}
\ee
Note this implies 
\[
\int_\Omega |w(x)-w(z)| dz<\infty, \quad \text{ for } a.e. x\in \Omega. 
\]
Since $w$ is finite a.e. in $\Omega$, we can choose $x_0\in\Omega$ such that 
\[
|w(x_0)|<\infty
\quad\text{and}\quad
\int_\Omega |w(z)-w(x_0)|dz<\infty.
\]
Consequently,
\[
\int_\Omega |w(z)|dz
\leq \int_\Omega |w(z)-w(x_0)|\,dz
+|\Omega||w(x_0)|<\infty.
\]
So $\avint_{\Omega}w$ is finite and well-defined.

Moreover, by (\ref{eq3_1_2}), we have 
\[
\|w-\avint_\Omega w\|_{L^p(\Omega)}
=
\left\|\frac1{|\Omega|}\int_\Omega|w(x)-w(z)|\,dz
\right\|_{L^p_x(\Omega)}\le C\|w\|_{\dot B^s_{p,r}(\Omega)}.
\]
So \eqref{eqBP_classical} holds. Particularly, we have
$w\in L^p(\Omega)$.

\medskip
\noindent\textit{Step 2.}
We prove \eqref{eqBP_1}. Let
\[
c:=\avint_{\Omega}w, 
\qquad
A:=\left(\avint_S w^{\frac1\lambda}\right)^\lambda.
\]

\medskip
\noindent\textit{Case 1.} $\lambda\geq 1$.

\noindent Applying Lemma~\ref{lem3_A} with
$m=1/\lambda$, by H\"{o}lder's inequality
and \eqref{eqBP_classical}, we obtain
\begin{align*}
|A-c|
&\leq \lambda\avint_S |w-c|\leq \lambda |S|^{-\frac1p}
\|w-c\|_{L^p(\Omega)}\leq C\|w\|_{\dot B^s_{p,r}(\Omega)}.
\end{align*}

\medskip
\noindent\textit{Case 2.} $0<\lambda<1$.

Let $t=1/\lambda>1$. By the assumptions on $p$
and $r$, we have either
\[
s>d\left(\frac1p-\frac1t\right)
\]
or
\[
s=d\left(\frac1p-\frac1t\right)
\quad\text{and}\quad r\leq t.
\]
It follows from Lemma~\ref{lemS_1}
and \eqref{eqBP_classical} that
\begin{align*}
\|w-c\|_{L^t(\Omega)}
&\leq C\|w-c\|_{B^s_{p,r}(\Omega)}=C\left(\|w-c\|_{L^p(\Omega)}
+\|w\|_{\dot B^s_{p,r}(\Omega)}\right)\leq C\|w\|_{\dot B^s_{p,r}(\Omega)}.
\end{align*}
Particularly, $w\in L^t(\Omega)$. By the reverse
triangle inequality in $L^t(S)$,
\begin{align*}
|A-c|
&=|S|^{-\frac1t}
\left|\|w\|_{L^t(S)}-\|c\|_{L^t(S)}\right|\leq |S|^{-\frac1t}\|w-c\|_{L^t(S)}\leq C\|w\|_{\dot B^s_{p,r}(\Omega)}.
\end{align*}
So in both cases, we have 
\[
  |A-c|\le C\|w\|_{\dot B^s_{p,r}(\Omega)}. 
\]
By this and \eqref{eqBP_classical}, we have
\begin{align*}
\left\|w-\left(\avint_S
w^{\frac1\lambda}\right)^\lambda
\right\|_{L^p(\Omega)}
&\leq \|w-c\|_{L^p(\Omega)}
+|\Omega|^{\frac1p}|A-c|\leq C\|w\|_{\dot B^s_{p,r}(\Omega)}.
\end{align*}
\qed

\newpage

\section*{AI acknowledgments}
We used Lean to check selected lemmas and proof. 
After doing so, we made minor modifications to the proofs of Lemma~\ref{Embedding:cpt} concerning points near the boundary, 
 Proposition~\ref{Prop:GN} case 3 when $p = \infty$, 
 and Theorem~\ref{thm1_1} concerning the necessity of \eqref{eqC_4} and \eqref{eqC_5}. As we acknowledged already, the alternative proof for the sufficiency part of Theorem~\ref{thmBP} in Appendix~\ref{Pf:Alternative} was derived by ChatGPT. ChatGPT also helped us find additional references. 

\section*{Acknowledgments} 
The first named author gratefully acknowledges support from the National Science Foundation (NSF Award No. 2531744) and Simons Foundation Travel Support for Mathematicians (MPS-TSM-00962572, KY). 

The second named author is partially supported by NSF Career Award DMS-2441137 and Simons Foundation Travel Support for Mathematicians 962527.

This project grew out of discussions between the authors during the Workshop for Research and Workforce Development in Fluid Mechanics II, held on April 25–26, 2026, at the University of Nebraska–Lincoln and supported by NSF Grant No. 2436937.


\begin{thebibliography}{99}

\bibitem{BT} M. Badiale and G. Tarantello,  \emph{A Sobolev-Hardy inequality with applications to a nonlinear elliptic equation arising in astrophysics},  Arch. Ration. Mech. Anal.,  \textbf{163}  (2002), pp. 259--293. 

\bibitem{BCD11} H. Bahouri, J.-Y. Chemin, and R. Danchin, \emph{Fourier Analysis and Nonlinear Partial Differential Equations}, Springer-Verlag, Berlin Heidelberg, 2011. 

\bibitem{BBM1} J. Bourgain, H. Brezis, and P. Mironescu, \emph{Another look at Sobolev spaces}, Optimal control and partial differential equations.  IOS, Amsterdam (2001),  pp. 439--455. 

\bibitem{BBM2} J. Bourgain, H. Brezis, and P. Mironescu, \emph{Limiting embedding theorems for $W^{s, p}$ when $s\uparrow 1$ and applications}, J. Anal. Math., \textbf{87} (2002), pp. 77--101.

\bibitem{BCG1} H. Bahouri, J.-Y. Chemin, and I. Gallagher, \emph{In\'{e}galit\'{e}s de Hardy pr\'{e}cis\'{e}es}, C. R. Math. Acad. Sci. Paris., \textbf{341} (2005), pp. 89--92. 

\bibitem{BCG2} H. Bahouri, J.-Y. Chemin, and I. Gallagher, \emph{Refined Hardy inequalities},  Ann. Sc. Norm. Super. Pisa Cl. Sci., \textbf{5} (2006), pp. 375--391. 

\bibitem{BaoChen} J. Bao and X. Chen, \emph{On the anisotropic Caffarelli--Kohn--Nirenberg type inequalities: Existence, symmetry breaking region and symmetry of extremal functions}, Commun. Contemp. Math., \textbf{27} (2025), 2550016.

\bibitem{BMS} G. Bourdaud, M. Moussai, and W. Sickel,
\emph{A necessary condition for composition in Besov spaces}, Complex Var. Elliptic Equ., \textbf{65} (2020), no.~1, pp. 22--39.


\bibitem{CKN} L. Caffarelli, R. Kohn, and L. Nirenberg, \emph{First order interpolation inequalities with weights}, Composition Math.,  \textbf{53} (1984),  pp. 259--275.

\bibitem{CW} F. Catrina and Z.Q. Wang, \emph{On the Caffarelli-Kohn-Nirenberg inequalities: Sharp constants, existence (and nonexistence), and symmetry of extremal functions}, Comm. Pure Appl. Math., \textbf{54} (2001), pp. 229--258.

\bibitem{CL} D. Chamorro and P.-G. Lemari\'e-Rieusset,
\emph{Real interpolation method, Lorentz spaces and refined Sobolev inequalities}, J. Funct. Anal., \textbf{265} (2013), no.~12, pp. 3219--3232.

\bibitem{CMN26} G. Cora, R. Musina and A.I. Nazarov, \emph{Hardy--Sobolev inequalities involving mixed radially and cylindrically symmetric weights},
Commun. Contemp. Math. (2026), 2650030.

\bibitem{DNS} S. Dahlke, E. Novak, and W. Sickel,
\emph{Optimal approximation of elliptic problems
by linear and nonlinear mappings II}, J. Complexity, \textbf{22} (2006), no.~4, pp. 549--603.

\bibitem{DeVore} R. A. DeVore, \emph{Nonlinear approximation}, Acta Numer.,  \textbf{7} (1998), pp. 51--150.

\bibitem{Dispa} S. Dispa, \emph{Intrinsic characterizations of Besov spaces
on Lipschitz sets}, Math. Nachr., \textbf{260} (2003), pp. 21--33.

\bibitem{DEL} J. Dolbeault, M.J. Esteban, and M. Loss, \emph{Rigidity versus symmetry breaking via nonlinear flows on cylinders and Euclidean spaces}, Invent. Math., \textbf{206} (2016), pp. 397--440.

\bibitem{DS23} R. Duarte and J. Drumond Silva, \emph{Weighted Gagliardo--Nirenberg interpolation inequalities}, J. Funct. Anal., \textbf{285} (2023), 110009.

\bibitem{FS} R. Frank and R. Seiringer, \emph{Non-linear ground state representations and sharp Hardy inequalities}, J. Funct. Anal., \textbf{255} (2008), pp. 3407--3430.

\bibitem{GM2009a} M. Gazzini and R. Musina, \emph{Hardy-Sobolev-Maz’ya inequalities: symmetry and breaking symmetry of extremal functions}, Commun. Contemp. Math., \text{11} (2009), no. 6, pp. 993--1007.


\bibitem{Guermond} J.-L. Guermond, \emph{Traces and Poincar\'{e} inequalities}, MATH 661 Lecture Notes, Part I, Chapter 2, Texas A\&M University, Fall 2017. Available at \url{https://people.tamu.edu/~guermond/M661_FALL_2017/chap02.pdf}.


\bibitem{HY25} X. Huang and D. Ye, \emph{On sharp anisotropic Hardy inequalities}, Int. Math. Res. Not. IMRN, \textbf{2025} (2025), 10.1093/imrn/rnaf110. 

\bibitem{JK} D. Jerison and C. E. Kenig, \emph{The inhomogeneous Dirichlet problem in Lipschitz sets}, J. Funct. Anal., \textbf{130} (1995), pp. 161--219.

\bibitem{LY21} Y.Y. Li and X. Yan, \emph{Asymptotic stability of homogeneous solutions to the Navier- Stokes equations in $\R^3$}, J.  Differential Equations, \textbf{297} (2021), pp. 226--245.

\bibitem{LY23} Y. Y. Li and X. Yan, \emph{Anisotropic Caffarelli-Kohn-Nirenberg type inequalities}, Adv.  Math., \textbf{419} (2023), 108958.

\bibitem{Lin} C.S. Lin, \emph{Interpolation inequalities with weights}, Comm. Partial Differential Equations, \textbf{11} (1986), pp. 1515–-1538.

\bibitem{Mazya} V. Maz'ya, \emph{Sobolev Spaces with Applications to Elliptic Partial Differential Equations}, 2nd revised and augmented ed., Grundlehren der mathematischen Wissenschaften 342, Springer, Berlin--Heidelberg, 2011.

\bibitem{MS} V.G. Maz’ya and T. Shaposhnikova, \emph{On the Bourgain, Brezis, and Mironescu theorem concerning limiting embeddings of fractional Sobolev spaces}, J. Funct. Anal., \textbf{195}  (2002),  pp. 230–238; Erratum, J. Funct. Anal., \textbf{201}  (2003),  pp. 298-–300.

\bibitem{M2008} R. Musina, \emph{Ground state solutions of a critical problem involving cylindrical weights}, Nonlinear Anal., \textbf{68} (2008), no. 12, pp. 3972–-3986.

\bibitem{MN25} R. Musina and A.I. Nazarov, \emph{Hardy type inequalities with mixed cylindrical-spherical weights: The general case}, Differential Integral Equations, \textbf{38} (2025), pp. 715--744.

\bibitem{MS26} D. Maldonado and J. Soria, \emph{Anisotropic Caffarelli--Kohn--Nirenberg inequalities with higher-order fractional derivatives},
arXiv:2606.22583 (2026).

\bibitem{NS18} H.-M. Nguyen and M. Squassina, \emph{Fractional Caffarelli-Kohn-Nirenberg inequalities}, J. Funct. Anal., \textbf{274} (2018), pp. pp. 2661--2672. 

\bibitem{NS2} H. Nguyen and M. Squassina, \emph{On Hardy and Caffarelli-Kohn-Nirenberg inequalities}, J. Anal. Math., \textbf{139} (2019),  pp. 773–-797.

\bibitem{ST2019} A. Seeger and W. Trebels, \emph{Embeddings for spaces of Lorentz--Sobolev type}, Math. Ann., \textbf{373} (2019), pp. 1017--1056.


\bibitem{SY24} Z. Shi and L. Yao, \emph{New estimates of Rychkov's universal extension operator for Lipschitz sets and some applications}, Math. Nach., \textbf{297} (2024), pp. 1407--1443. 

\bibitem{TT} A. Tertikas and K. Tintarev, \emph{On existence of minimizers for the Hardy-Sobolev-Maz’ya inequality}, Ann. Mat. Pura Appl., \textbf{186} (2007), pp. 645–-662.

\bibitem{Weber} J. Weber, \emph{Introduction to Sobolev Spaces},
Lecture Notes, UNICAMP, 2018, revised November 17, 2025.
\url{https://www.math.stonybrook.edu/~joa/PUBLICATIONS/SOBOLEV.pdf}

\bibitem{Y26} K. Yamazaki, \emph{Partial Differential Equations in Fluid Mechanics: Deterministic and Stochastic Models}, De Gruyter, 2026, \url{https://doi.org/10.1515/9783111349985}

\end{thebibliography}
\end{document}